\documentclass[11pt,a4paper]{amsart}
\usepackage[utf8]{inputenc}
\usepackage[T1]{fontenc}
\usepackage{mathpazo}

\usepackage[english]{babel}
\usepackage{amsmath,amssymb,mathtools}
\usepackage{microtype,needspace}
\usepackage[hmargin=1in,vmargin=0.80in]{geometry}
\usepackage[hidelinks]{hyperref}

\newtheorem{mainthm}{Theorem}

\newtheorem{teo}{Theorem}
\newtheorem{lema}[teo]{Lemma}
\newtheorem{prop}[teo]{Proposition}
\newtheorem{cor}[teo]{Corollary}

\newcommand{\E}{\mathbb E}
\newcommand{\C}{\mathbb C}
\newcommand{\R}{\mathbb R}
\newcommand{\Om}{\Omega_m}
\newcommand{\kap}{\kappa_m}

\newcommand{\eps}{\varepsilon}
\newcommand{\dd}{\,\mathrm d}
\newcommand{\av}[1]{\left\langle #1\right\rangle}
\newcommand{\sub}[1]{\par\smallskip\noindent\textbf{#1.}\enspace\ignorespaces}
\newcommand{\doi}[1]{\href{https://doi.org/#1}{#1}}

\allowdisplaybreaks[1]
\title[The sharp constants in Blei's Khintchine inequality]{Blei's $L^1$ Khintchine inequality: solution of the sharp constant problem}
\author{Wasthenny Vasconcelos Cavalcante}
\email{wasthenny.wvc@gmail.com}
\author{Daniel N\'u\~nez-Alarc\'on}
\address{Departamento de Matem\'aticas, Universidad Nacional de Colombia, Bogot\'a, 111321, Colombia}
\email{dnuneza@unal.edu.co}
\date{}
\hypersetup{pdftitle={Blei's L1 Khintchine inequality: solution of the sharp constant problem},
pdfauthor={Wasthenny Vasconcelos Cavalcante and Daniel Núñez-Alarcón}}

\begin{document}
\begin{abstract}
We solve the problem of the sharp constant in Blei's discrete $L^1$ Khintchine inequality. For independent variables uniform on the $m$th roots of unity and complex coefficients, the best constant in $\|a\|_2\le B\E|\sum_j a_j\xi_j|$ is $(m/\sqrt2)\tan(\pi/(2m))$ for $2\le m\le7$ and $2/\sqrt\pi$ for $m\ge8$. We characterize extremizers and minimizing sequences and determine the multiple constants. For independent unimodular variables with the first seven complex moments equal to zero, we prove the sharp fourth-moment remainder in the Gaussian lower bound, show that six vanishing moments do not suffice for the universal Gaussian lower bound, and determine the first-order correction $1/(16n)$ to the normalized optimal lower constant in dimension $n$. For continuous Steinhaus variables we also determine the exact lower constant for the truncated expectation $\E\max\{t\|a\|_2,|\sum_j a_j\zeta_j|\}$ when $0\le t\le3/10$: the constant is $\sqrt\pi/2+\int_0^t(1-e^{-u^2})\dd u$. We determine the exact two-moment relaxation arising from selective randomization and obtain the dimension-independent upper bound $1.119096$ for the complex Littlewood $4/3$ constant.
\end{abstract}
\maketitle

\section{Introduction}\label{intro}
Write $\mathbb T=\{z\in\C:|z|=1\}$. Fix an integer $m\ge2$ and let $\omega=e^{2\pi i/m}$ and $\Om=\{1,\omega,\ldots,\omega^{m-1}\}$. An $m$-Steinhaus variable is a random variable uniformly distributed on $\Om$. For $a=(a_j)_{j=1}^n\in\C^n$, write $\|a\|_p=(\sum_j|a_j|^p)^{1/p}$ for $1\le p<\infty$ and $\|a\|_\infty=\max_j|a_j|$. Given independent $m$-Steinhaus variables $\xi_1,\ldots,\xi_n$, put
\begin{equation}\label{def}
 M_m(a)=\E\left|\sum_{j=1}^n a_j\xi_j\right|,\qquad
 A_{1,m}=\inf_{n\ge1}\inf_{0\ne a\in\C^n}\frac{M_m(a)}{\|a\|_2}.
\end{equation}

Since $\E\xi_j=0$ and $|\xi_j|=1$, independence gives $\|\sum_j a_j\xi_j\|_{L^2}=\|a\|_2$. For this discrete law, the best constant in Blei's inequality $\|a\|_2\le\mathcal B_{m,1}M_m(a)$ is $\mathcal B_{m,1}=A_{1,m}^{-1}$.

Blei \cite[Chapter II, \S6, pp.~30--31]{blei} introduced the constant $\kappa_K(m)$ in (6.11), which for complex scalars is $\mathcal B_{m,1}$, and left open its determination for $3\le m<\infty$. In our earlier work with Pellegrino and Rueda \cite[Theorems 2.5 and 3.3]{cnpr}, we obtained, for $m\ge3$,
\[
 \mathcal B_{m,1}\le \frac{2}{\sqrt\pi}\sec\!\left(\frac{\pi}{m}\right).
\]
In \cite[Section 3]{caro}, the second author with Caro-Montoya and Serrano-Rodr\'iguez extended the discrete inequality to $\ell_r$ norms, $r\ge2$.

The vector $(1,-1)/\sqrt2$ and, for $m\ge3$, the vectors $(n^{-1/2},\ldots,n^{-1/2})$ as $n\to\infty$ give two upper bounds for $A_{1,m}$. The corresponding values are
\[
 \kap=\frac{\sqrt2}{m}\cot\!\left(\frac{\pi}{2m}\right),
 \qquad \gamma=\frac{\sqrt\pi}{2}.
\]
For $m=2$, the first expression gives $\kappa_2=1/\sqrt2$. We prove that the smaller of these quantities is the best constant.

\Needspace{10\baselineskip}
\begin{mainthm}[Best constant and extremizers]\label{main}
For every integer $m\ge2$, the constant in \eqref{def} is
\begin{equation}\label{formula}
 A_{1,m}=\min\{\kap,\gamma\}
 =\begin{cases}
 \dfrac{\sqrt2}{m}\cot\!\left(\dfrac{\pi}{2m}\right),&2\le m\le7,\\[6pt]
 \dfrac{\sqrt\pi}{2},&m\ge8.
 \end{cases}
\end{equation}
If $2\le m\le7$, a nonzero vector $a$ attains equality in $M_m(a)\ge A_{1,m}\|a\|_2$ if and only if its support consists of two distinct indices $i,j$ and $a_j/a_i\in-\Om$. If $m\ge8$, equality is impossible for any nonzero finite vector.
\end{mainthm}

Thus the best constant in Blei's inequality is
\[
 \mathcal B_{m,1}=
 \begin{cases}
 \dfrac{m}{\sqrt2}\tan\!\left(\dfrac{\pi}{2m}\right),&2\le m\le7,\\[5pt]
 \dfrac{2}{\sqrt\pi},&m\ge8.
 \end{cases}
\]
The Gaussian regime admits a stability estimate for a larger class of distributions.

\Needspace{10\baselineskip}
\begin{mainthm}[Sharp stability]\label{stab}
Let $\xi_1,\ldots,\xi_n$ be independent complex random variables, not necessarily identically distributed, such that
\begin{equation}\label{mom}
 |\xi_j|=1\ \text{almost surely},\qquad \E\xi_j^k=0
 \quad(1\le k\le7,\ 1\le j\le n).
\end{equation}
Then, for every $a\in\C^n\setminus\{0\}$, with
\[
 \eps=2(\kappa_8-\gamma)=\frac{\sqrt2}{4}\cot\frac{\pi}{16}-\sqrt\pi,
\]
\begin{equation}\label{stability}
 \E\left|\sum_{j=1}^n a_j\xi_j\right|
 \ge \gamma\|a\|_2+\eps\frac{\|a\|_4^4}{\|a\|_2^3}.
\end{equation}
The coefficient $\eps$ is optimal. Equality holds precisely when the support of $a$ consists of two distinct indices $i,j$ with $|a_i|=|a_j|$, and the variables $a_i\xi_i/|a_i|$ and $a_j\xi_j/|a_j|$ are uniform on the same rotated octagon $\lambda\Omega_8$, $|\lambda|=1$.
In particular, \eqref{stability} holds when $\xi_j$ is uniform on the $m_j$th roots of unity, with arbitrary $m_j\ge8$.
\end{mainthm}
The example $(1,-1)/\sqrt2$ for the eighth roots of unity realizes the optimal coefficient. Seven is the smallest integer $k$ for which vanishing of the first $k$ complex moments implies the Gaussian lower bound. The best uniform lower bound in a fixed dimension admits a different first-order correction.

Put $\alpha=\eps/\gamma$ and, for each integer $n\ge1$, let
\begin{equation}\label{dimdelta}
 d_n=\begin{cases}
 \max\big\{\alpha/n,\,877/10^6-391n/10^8\big\},&1\le n<104,\\[3pt]
 \dfrac{1}{16n}-\dfrac{67}{500n^{3/2}}-\dfrac{15}{512n^2},&n\ge104.
 \end{cases}
\end{equation}

\Needspace{8\baselineskip}
\begin{mainthm}[Effective dimensional bound]\label{effdim}
Under the hypotheses of Theorem~\ref{stab}, for every $a\in\C^n$,
\begin{equation}\label{effbound}
 \E\left|\sum_{j=1}^n a_j\xi_j\right|\ge\gamma(1+d_n)\|a\|_2.
\end{equation}
If $D_n$ denotes the infimum of $\E|\sum_{j=1}^n a_j\xi_j|/\|a\|_2$ over all such laws and all $a\ne0$, then
\begin{equation}\label{effasym}
 D_n=\gamma\left(1+\frac{1}{16n}+O(n^{-3/2})\right)
 \qquad(n\to\infty).
\end{equation}
In particular, the first-order coefficient $1/16$ is sharp in the uniform dimensional estimate.
\end{mainthm}
We next consider continuous Steinhaus variables $\zeta_j$ (uniform on the unit circle). For $t\ge0$ put
\[
 \Psi(t)=\int_0^t(1-e^{-u^2})\dd u.
\]
The quantity $\gamma+\Psi(t)$ is the expected value of $\max\{t,|G|\}$ for the complex Gaussian $G$ of density $\pi^{-1}e^{-|z|^2}$.

\Needspace{9\baselineskip}
\begin{mainthm}[Truncated Steinhaus inequality]\label{truncthm}
For independent continuous Steinhaus variables $\zeta_j$, every nonzero $a\in\C^n$ and every $0\le t\le3/10$,
\begin{equation}\label{truncstable}
 \E\max\left\{t\|a\|_2,\left|\sum_j a_j\zeta_j\right|\right\}
 \ge (\gamma+\Psi(t))\|a\|_2+
 \frac1{10^4}\frac{\|a\|_4^4}{\|a\|_2^3}.
\end{equation}
In particular, the infimum over all $n$ and all normalized vectors $\|a\|_2=1$ equals $\gamma+\Psi(t)$ and is not attained. For each fixed $t$ in this interval, a sequence of normalized vectors is minimizing if and only if its largest coefficient tends to zero.
\end{mainthm}

Littlewood's $4/3$ inequality \cite{littlewood} has the classical complex upper bound $2/\sqrt\pi$, obtained from the two mixed-norm inequalities (see \cite[Chapter II, \S6]{blei}) and Sawa's constant \cite{sawa}. The truncation gives a strict improvement independent of the dimension.

\Needspace{7\baselineskip}
\begin{mainthm}[Complex Littlewood inequality]\label{uniformlittlewood}
For every finite complex matrix $(a_{ij})$,
\[
 \left(\sum_{i,j}|a_{ij}|^{4/3}\right)^{3/4}
 \le1.119096\sup_{|x_i|,|y_j|\le1}
          \left|\sum_{i,j}a_{ij}x_i y_j\right|.
\]
\end{mainthm}

Theorem~\ref{truncthm} is proved in Section~\ref{truncated}, using the central beta comparison and radial Fourier inversion. In Section~\ref{aplic} we establish the necessity of the moment hypothesis, characterize minimizing sequences, determine the sharp constants in the multiple inequality, and derive finite-dimensional Littlewood bounds complementary to Theorem~\ref{uniformlittlewood}. The proof of the latter combines the truncated inequality, the exact two-moment problem arising from Blei's mixed-norm interpolation and selective randomization in the two matrix orientations.

For Rademacher variables, Szarek \cite{szarek} found the best lower constant for $p=1$. Haagerup \cite{haag} determined the best constants for the other exponents and developed the integral method used in our Fourier reduction. Nazarov and Podkorytov \cite{np} subsequently gave a distribution-function approach to the Rademacher inequality. For variables uniform on the circle, the $L^1$ constant was determined by Sawa \cite{sawa}; K\"onig \cite{konig} settled the range $0<p<1$, while K\"onig and Kwapie\'{n} \cite{kk} treated the higher moments of rotationally invariant random vectors. In another direction, Jakimiuk, Tang and Tkocz \cite{jtt} obtained deficit estimates in the sharp $L^p$--$L^2$ inequalities, $p\ge2$, for sums of independent random vectors uniform on Euclidean spheres. For the continuous Steinhaus distribution, the preprint of Eriksson \cite[Theorem 1.1]{eriksson} announces a sharp stability estimate with coefficient $2(2\sqrt2/\pi-\gamma)$ in the normalization of \eqref{stability}. Theorem~\ref{stab} gives the sharp uniform estimate for the class of laws defined by \eqref{mom}, including the nonidentically distributed case.

The Fourier reduction in Section~\ref{four} associates a scalar function $F(s)$, $s\ge2$, with each distribution. For $3\le m\le7$, we prove that $F_m(s)>F_m(2)=\kappa_m$ for $s>2$. Under \eqref{mom}, we obtain $F(s)\ge\gamma+\eps/s$. These estimates give the desired inequalities when $\max_j|a_j|^2\le\|a\|_2^2/2$. The dimensional estimate follows from a higher-order comparison at the origin, a summable tail recurrence and an affine minorant in the squared coefficients. The remaining case is treated by angular estimates. The cotangent regime uses the geometry of two independent chords and a localized integral estimate. For the Gaussian regime the Helmholtz equation controls the tail of the Fourier integral, while a strict interpolation of the tails and a beta comparison retain the two-term endpoint.

\section{Upper bounds and the Rademacher case}\label{candidatos}
\subsection{Two-term sums and the Gaussian limit}
Let $\xi_1,\xi_2$ be independent $m$-Steinhaus variables. Since $\xi_2/\xi_1$ is uniform on $\Om$, summing a trigonometric progression gives
\begin{equation}
 f_m:=\E|\xi_1-\xi_2|=\frac2m\sum_{k=0}^{m-1}\sin\frac{\pi k}{m}
 =\frac2m\cot\frac{\pi}{2m}=\sqrt2\,\kap.
 \label{cot}
\end{equation}
Thus $(1,-1)/\sqrt2$ gives $A_{1,m}\le\kap$. Multiplication by an element of $\Om$ preserves the distribution of each variable, which accounts for the phases in Theorem~\ref{main}.

For $m\ge3$, $\E\xi=\E\xi^2=0$ for an $m$-Steinhaus variable $\xi$. Identifying $\C$ with $\R^2$, its covariance matrix is $\tfrac12\mathrm{Id}_2$. By the central limit theorem, $n^{-1/2}\sum_{j=1}^n\xi_j$ converges in distribution to a random variable $G$ with density $\pi^{-1}e^{-|z|^2}$ on $\C$. The moduli have second moment one and hence are uniformly integrable. Consequently,
\begin{equation}\label{clt}
 \lim_{n\to\infty}\E\left|\frac1{\sqrt n}\sum_{j=1}^n\xi_j\right|
 =\E|G|=2\int_0^\infty r^2e^{-r^2}\dd r=\gamma .
\end{equation}
The numbers $\kap$ increase strictly with $m$, since $x\cot x$ decreases on $(0,\pi/2]$. Also $\kappa_7<\gamma<\kappa_8$. Indeed, $x\cot x\le1-x^2/3$ on this interval, as follows by differentiating $(1-x^2/3)\sin x-x\cos x$ and using $\sin x-x\cos x\ge0$. In particular, with $p_0=333/106$, $f_7\le4/\pi-\pi/147<4/p_0-p_0/147<313/250$. Since
\[
 \frac{p_0}{4}-\frac12\left(\frac{313}{250}\right)^2>\frac1{625},
\]
we have $\kappa_7<\gamma$. For the eighth roots put $c=\cos(\pi/8)$. The bounds $141421356/10^8<\sqrt2<141421357/10^8$ and $c^2=(2+\sqrt2)/4$ give $9238795/10^7<c<9238796/10^7$. Direct squaring gives
\begin{equation}\label{f8lower}
 \frac{125683}{10^5}<f_8=\frac14\sqrt{\frac{1+c}{1-c}}<\frac{125684}{10^5}.
\end{equation}
In particular $f_8^2>11/7>\pi/2$, so $\gamma<\kappa_8$. We will also use
\begin{equation}\label{eps-bounds}
 0<\eps=2(\kappa_8-\gamma)=\sqrt2(f_8-\sqrt2\gamma)<\frac{51}{10^4},
 \qquad
 \frac{125329}{10^5}<\sqrt2\gamma<\frac{1253315}{10^6}.
\end{equation}
These follow from \eqref{f8lower}, $333/106<\pi<355/113$ and $\sqrt2<99/70$.

\subsection{The classical case \texorpdfstring{$m=2$}{m=2} with complex coefficients}
The Fourier argument on the cube in \cite[\S3.1]{dds} applies also to complex coefficients. For independent Rademacher variables $\epsilon_j$, let $g(\epsilon)=|\sum_j a_j\epsilon_j|$. If $\epsilon^{(i)}$ is obtained from $\epsilon$ by reversing its $i$th sign, put $\partial_i g=(g(\epsilon)-g(\epsilon^{(i)}))/2$. Then $|\partial_i g|\le |a_i|$. In the orthonormal Walsh basis $\chi_S(\epsilon)=\prod_{j\in S}\epsilon_j$, only terms of even degree occur in $g$, since $g(-\epsilon)=g(\epsilon)$. Parseval's identity gives
\[
 2\operatorname{Var}(g)\le\sum_S |S|\,|\widehat g(S)|^2
 =\sum_i\E|\partial_i g|^2\le\sum_i|a_i|^2=\E g^2.
\]
Thus $(\E g)^2\ge\|a\|_2^2/2$.

If equality holds, $g$ has only terms of degrees zero and two and $|\partial_i g|=|a_i|$ everywhere on the cube. Write $g=c+\sum_{i<j}b_{ij}\epsilon_i\epsilon_j$, where $b_{ji}=b_{ij}\in\R$. Since $(\sum_{j\ne i}b_{ij}\epsilon_j)^2$ is constant, $b_{ij}b_{ik}=0$ whenever $j\ne k$ (with $j,k\ne i$). The pairs with nonzero coefficients are therefore disjoint. Two distinct such pairs would produce a nonzero term of degree four in $g^2=|\sum_j a_j\epsilon_j|^2$, which has degree at most two. If $a\ne0$, exactly one pair remains. The corresponding coefficients $a_i,a_j$ have modulus $|b_{ij}|$, while all others vanish. The identity $(\E g)^2=\|a\|_2^2/2$ gives $c=|b_{ij}|$; hence some choice of signs makes the sum zero, and $a_j=\pm a_i$. Conversely, these pairs attain equality by \eqref{cot}.

\section{A weighted Fourier reduction}\label{four}
For a mean-zero random variable $\xi$ taking values in the unit circle, identify $\C$ with $\R^2$ and use the real inner product. Write
\[
 K(x)=\E e^{i\langle x,\xi\rangle},\qquad
 K(r,\theta):=K\big(r(\cos\theta,\sin\theta)\big)=\E e^{irX_\theta},
 \quad X_\theta=\operatorname{Re}(e^{-i\theta}\xi).
\]
Let $\av{h}_\theta=(2\pi)^{-1}\int_0^{2\pi}h(\theta)\dd\theta$ and
$\dd\mu=r^{-2}\dd r\,\dd\theta/(2\pi)$ on $(0,\infty)\times[0,2\pi)$. We shall use the angular mean
\[
 \varphi(r)=\av{K(r,\theta)}_\theta
 =\frac1{2\pi}\int_0^{2\pi}\cos(r\cos\theta)\dd\theta,
\]
which is independent of the law of $\xi$, since $|\xi|=1$. For $p\in\{2,4,6\}$ and $R>0$, let
\[
 L_p(R)=\frac1R+\int_0^R(1-\varphi(r)^p)\frac{\dd r}{r^2}.
\]
For $s\ge2$, put
\[
 I(s)=\int(1-|K|^s)\dd\mu,\qquad F(s)=I(s)/\sqrt{s}.
\]
The integral converges because $K=1+O(r^2)$ at the origin and $|K|\le1$. For the uniform distribution on $\Om$, write $K_m,I_m,F_m$. The real parameter $s$ is auxiliary; the Khintchine exponent is always one.

The identity $\int_0^\infty(1-\cos(rt))r^{-2}\dd r=\pi|t|/2$ and the angular average $\av{|\cos\theta|}_\theta=2/\pi$ give
\begin{equation}\label{fourier}
 |z|=\int\big(1-\cos(r\operatorname{Re}(e^{-i\theta}z))\big)\dd\mu .
\end{equation}
If $\xi'$ is an independent copy of $\xi$, the characteristic function of $\xi-\xi'$ is $|K|^2$. Thus $I(2)=\E|\xi-\xi'|$, and \eqref{cot} gives $F_m(2)=\kap$.

\Needspace{7\baselineskip}
\begin{lema}[Weighted reduction]\label{pond}
Let the $\xi_j$ be independent, mean-zero random variables of modulus one. Denote the functions associated with the law of $\xi_j$ by $K^{(j)},I^{(j)},F^{(j)}$. If $r_j=|a_j|>0$, $q_j\in(0,1/2]$ and $\sum_jq_j=1$, then
\begin{equation}\label{weights}
 \E\left|\sum_j a_j\xi_j\right|
 \ge\sum_j q_j r_j I^{(j)}(1/q_j)=\sum_j r_j\sqrt{q_j}\,F^{(j)}(1/q_j).
\end{equation}
\end{lema}
\begin{proof}
Write $a_j=r_je^{i\phi_j}$ and $L_j=K^{(j)}(r_jr,\theta-\phi_j)$. Independence gives $\prod_j L_j$ as the characteristic function of the sum. By the weighted arithmetic--geometric mean inequality,
\[
 \operatorname{Re}\prod_j L_j\le\prod_j|L_j|
 =\prod_j(|L_j|^{1/q_j})^{q_j}\le\sum_jq_j |L_j|^{1/q_j}.
\]
Subtract from one and use \eqref{fourier}, shifting the angle and making the change of variable $v=r_jr$ in each summand. Tonelli's theorem applies to the nonnegative integrands.
\end{proof}

Normalize $\sum_jr_j^2=1$ and omit zero coefficients. If $\max_j r_j^2\le1/2$, taking $q_j=r_j^2$ yields, in the uniform case,
\begin{equation}\label{amgm}
 M_m(a)\ge\sum_j p_j F_m(1/p_j),\qquad p_j=r_j^2.
\end{equation}
If one $p_j$ exceeds $1/2$, these weights are no longer admissible. The remaining vectors are treated by conditioning on a coefficient of largest modulus.

We shall use the following estimate for the gamma ratio:
\begin{equation}\label{gammarefined}
 \frac{\Gamma(x+1)^2}{\Gamma(x+1/2)^2}>
 f(x):=x+\frac14+\frac1{32(x+1/2)}\qquad(x>0).
\end{equation}
To see this, let $H(x)=\Gamma(x+1)^2/(\Gamma(x+1/2)^2f(x))$. The gamma recurrence gives $H(x+1)<H(x)$, since
\[
 (x+1/2)^2 f(x+1)-(x+1)^2 f(x)
     =\frac{6x+1}{64(2x+1)(2x+3)}>0 .
\]
Stirling's formula gives $H(x+k)\to1$ as $k\to\infty$ through integers, proving \eqref{gammarefined}. 
In particular, for $x\ge1$,
\begin{equation}\label{wallisstrong}
 \frac{\Gamma(x+1)}{\Gamma(x+1/2)}>\sqrt{x}\left(1+\frac{1}{8x}\right),
\end{equation}
since $1/[32(x+1/2)]>1/(64x)$.

\section{The cotangent regime}\label{pequenos}
Throughout this section $3\le m\le7$. We first establish the scalar inequality that treats vectors without a dominant coefficient, and then obtain a radial bound for the remaining vectors.

\begin{prop}\label{smallscalar}
For $3\le m\le7$, $F_m(s)>F_m(2)=\kap$ whenever $s>2$.
\end{prop}

\subsection{Two differences}\label{cub}
Let $J_1=I_m(2)=f_m$ and
\[
 J_2=I_m(4)=\E|\xi_1-\xi'_1+\xi_2-\xi'_2|,
\]
where all four variables are independent. Conditioning on the lengths of the two chords gives the bounds we need.

For $N\ge2$ put $G_N(t)=N^{-1}\sum_{j=0}^{N-1}|1-t e^{2\pi i j/N}|$. Write
\[
 (1-z)^{1/2}=1-\sum_{j\ge1}c_jz^j,
 \qquad c_1=1/2,\quad c_{j+1}=\frac{2j-1}{2j+2}c_j.
\]
For $0\le t<1$, expansion of $|1-t\xi|=|(1-t\xi)^{1/2}|^2$ and averaging over the $N$th roots of unity give
\begin{equation}\label{chordg}
 G_N(t)\ge 1+\sum_{j=1}^k c_j^2t^{2j}-\frac{2c_Nt^N}{1-t^N}\qquad(k\ge1).
\end{equation}
In fact, the terms linear in the series sum to $-2\sum_{\ell\ge1}c_{\ell N}t^{\ell N}$; the quadratic terms that survive averaging have positive coefficients and include all diagonal terms. Since the $c_j$ decrease, the stated bound follows.

For odd $m$, set $r_k=2\sin(\pi k/m)$, $1\le k\le(m-1)/2$. A difference of two independent roots is zero with probability $1/m$ and has length $r_k$ with probability $2/m$. Conditional on this length its direction is uniform on a rotated copy of the $2m$th roots of unity: indeed, $1-\omega^k=-2i e^{\pi i k/m}\sin(\pi k/m)$, and the opposite chord also occurs. The rotations for different lengths differ by a $2m$th root of unity. Conditioning on both lengths, and using $G_{2m}(1)=f_{2m}$, gives
\begin{equation}\label{chordlower}
 J_2= \frac{2f_m}{m}(1+f_{2m})+
 \frac8{m^2}\sum_{1\le i<j\le(m-1)/2}r_jG_{2m}(r_i/r_j).
\end{equation}
Here the first term includes the contributions when one chord is zero or the two positive lengths coincide, since $f_m=(2/m)\sum_k r_k$. For $m=3$ the sum is empty. For $m=5,7$ there are just one and three off-diagonal terms, respectively.

For even $m$, write $r_k=2\sin(\pi k/m)$, $1\le k\le m/2$. The conditional directions are uniform on a rotated copy of the $m$th roots, and the relative angle between lengths $r_i,r_j$ is $\pi(i-j)/m$ modulo $2\pi/m$. For $m=4$ the positive lengths $\sqrt2,2$ have probabilities $1/2,1/4$; the mean length of their sum is $(\sqrt2+\sqrt{10})/2$. For $m=6$ the positive lengths $1,\sqrt3,2$ have probabilities $1/3,1/3,1/6$; the means for the three distinct pairs are respectively
\[
 \frac{3+\sqrt7}{3},\qquad \frac{2+\sqrt3+\sqrt7}{3},\qquad
 \frac{1+\sqrt7+\sqrt{13}}3.
\]
These follow from the cosine rule at the angles just described. Adding the zero and equal-length contributions gives
\begin{align*}
 m=4:\quad J_2&=f_4\left(\frac58+\frac{\sqrt2}{4}\right)+\frac{\sqrt2+\sqrt{10}}8,\\
 m=6:\quad J_2&=f_6\left(\frac12+\frac{\sqrt3}{9}\right)+\frac{9+\sqrt3+4\sqrt7+\sqrt{13}}{27}.
\end{align*}
The estimates we shall use are
\begin{equation}\label{chordcomparison}
 J_2>\frac{17}{16}J_1+q_m\quad(4\le m\le7),
 \qquad J_2>\frac{69}{40}\quad(m=3),
\end{equation}
where $q_4=q_5=37/80$ and $q_6=q_7=6/13$.
They follow directly from the chord formulas above; see the Appendix for the elementary inequalities. For $4\le m\le7$, monotonicity of $f_m$ and the bound $x\cot x\le1-x^2/3$ give
\begin{equation}\label{finterval}
 f_-\le J_1<f_+,\qquad f_-:=\frac{1+\sqrt2}{2},\quad
 f_+:=\frac4{p_0}-\frac{p_0}{147},\quad p_0:=\frac{333}{106}.
\end{equation}
Indeed, $f_4=f_-$ and $f_7\le4/\pi-\pi/147<f_+<313/250$.

\subsection{The interval \texorpdfstring{$2\le s\le4$}{2 to 4}}\label{shortscalar}
Write $s=2+2u$, $0<u\le1$, and $y=|K_m(r,\theta)|^2$. Put
\[
 D_j=\int y(1-y)^j\dd\mu\quad(j\ge1),\qquad D_1=J_2-J_1.
\]
These integrals converge because $y=1+O(r^2)$ at the origin. Put $a=D_1/J_1$, $w=D_2/J_1$ and $z=w/a$. We have $D_1>0$ since $y=1-r^2/2+O(r^3)$ uniformly in $\theta$ near zero. Let $\nu$ be the probability measure $y(1-y)\dd\mu/D_1$ on the Fourier variables $(r,\theta)$ and put $v=1-y$, so $z=\int v\dd\nu$. The factor $y(1-y)$ ensures that $0<v<1$ holds $\nu$-almost everywhere.

For $0\le u\le1$ and $0\le v<1$, define
\[
 \Psi_u(v)=\int_0^1(1-vt)^{u-1}\dd t.
\]
In particular $\Psi_0(v)=-\log(1-v)/v$, with value one at zero. These functions are increasing and convex in $v$, and
\begin{equation}\label{psiidentity}
 \frac{I_m(2+2u)}{J_1}=1+ua\int \Psi_u(v)\dd\nu\qquad(0<u\le1).
\end{equation}
If $a\ge1/2$, the right-hand side is at least $1+u/2>\sqrt{1+u}$. Suppose henceforth that $a<1/2$.
We shall find a probability measure $\rho$ supported on $[0,1/3]$ such that
\begin{equation}\label{dif}
 \begin{gathered}
 a>\sqrt2-1,\qquad a\int\Psi_0(v)\dd\rho\ge1/2,\\
 \int \Psi_u(v)\dd\nu\ge\int \Psi_u(v)\dd\rho\qquad(0<u\le1).
 \end{gathered}
\end{equation}
These conditions suffice for the whole interval. In fact, the second derivative of
$\log \int\Psi_u(v)\dd\rho$ is the variance of $\log(1-vt)$ under the probability measure proportional to $(1-vt)^{u-1}\dd\rho(v)\dd t$. It is at most $(\log(3/2))^2/4\le25/576$. On the other hand, writing $b=\sqrt{1+u}$,
\[
 -\frac{\dd^2}{\dd u^2}\log(1+\sqrt{1+u})
 =\frac{1}{4b^3}\left(1-\frac{b^2}{(1+b)^2}\right)
 >\frac4{75}>\frac{25}{576}.
\]
Here $1\le b\le\sqrt2<3/2$, $b^3<3$, and the trapezoid bound gives $\log(3/2)\le5/12$. Thus
$u\mapsto\log\big(a(1+\sqrt{1+u})\int\Psi_u(v)\dd\rho\big)$ is concave. Its endpoint values are nonnegative at zero and strictly positive at one. By \eqref{psiidentity} this implies $F_m(2+2u)>\kap$ for $0<u\le1$.

To construct $\rho$, we first estimate $D_2$ by splitting the radial integral at $r=2$. For $0<c<1$, put $d=1-c$ and $h_c(t)=t(t-d)^2-c^2$. The nonnegativity of $y(1-y-c)^2$ on $r>2$ gives
\begin{equation}\label{D2split}
 D_2\ge 2cD_1+c^2(J_1-1/2)+\int_0^2\av{h_c(y)}_\theta\frac{\dd r}{r^2}.
\end{equation}
Indeed, $\int_{r>2}y\dd\mu=1/2+\int_0^2\av{1-y}_\theta\dd r/r^2-J_1$; substituting this identity after expanding the square gives \eqref{D2split}.

For $0\le r\le2$ put $x=r^2/4$. Expanding $e^{ir\cos\theta}$ as the product of the series for $e^{ir e^{i\theta}/2}$ and $e^{ir e^{-i\theta}/2}$, its Fourier coefficient of order $k\ge0$ is $i^k b_k(r)$, where
\[
 b_k(r)=\sum_{\ell\ge0}\frac{(-1)^\ell(r/2)^{k+2\ell}}{\ell!(k+\ell)!}.
\]
The series is alternating with decreasing terms for $0\le r\le2$, so $|b_k(r)|\le(r/2)^k/k!$. Averaging over the $m$th roots keeps only frequencies divisible by $m$. In particular, $b_0=\varphi$ and
\begin{equation}\label{angularvariance}
 \av{|K_m-\varphi|^2}_\theta\le2\sum_{\ell\ge1}\frac{x^{\ell m}}{((\ell m)!)^2}
 \le\frac{3x^m}{(m!)^2}.
\end{equation}
The last bound follows from the geometric majorant, since the ratio of consecutive terms is at most $1/((m+1)\cdots(2m))^2<1/3$.

For $H(\zeta)=h_c(|\zeta|^2)$ on $\R^2$, the tangential and radial eigenvalues of its Hessian, with $t=|\zeta|^2$, are $2h_c'(t)$ and $2h_c'(t)+4th_c''(t)$. They are respectively
\[
 6t^2-8dt+2d^2,\qquad 30t^2-24dt+2d^2,
\]
and both are at least $-14d^2/5$ by completing the square. Taylor's formula and $\av{K_m-\varphi}_\theta=0$ give
\[
 \av{h_c(y)}_\theta\ge h_c(\varphi^2)-\frac75 d^2\av{|K_m-\varphi|^2}_\theta .
\]
Integrating \eqref{angularvariance} and using \eqref{D2split}, we obtain
\begin{equation}\label{D2lower}
 D_2\ge 2cD_1+c^2J_1-M-\frac{21d^2}{10(2m-1)(m!)^2},
 \qquad M=\frac{c^2}{2}-\int_0^2 h_c(\varphi(r)^2)\frac{\dd r}{r^2}.
\end{equation}
Take $c=5/7$, so $d=2/7$. Write $\eta_m=21d^2/[10(2m-1)(m!)^2]$, which decreases with $m$. Then
\begin{equation}\label{D2uniform}
 D_2\ge\frac{10}{7}D_1+\frac{25}{49}J_1-M-\eta_m .
\end{equation}

For $m\ge4$, the chord comparison and \eqref{finterval} give $a>3/7>\sqrt2-1$. To improve on Jensen's inequality at the mean $z$, retain a portion of the measure near the origin. If $r\le1/\sqrt8$, the inequalities
\[
 1-r^2/2\le y\le1-r^2/2+r^4/8
\]
follow from the second and fourth moments of $X_\theta-X'_\theta$: its second moment is one and its fourth moment is at most three. Therefore $v\le1/16$ and
\[
 \int_{r\le1/\sqrt8}y(1-y)\dd\mu\ge\frac{465}{1024\sqrt8}>\frac{f_m}{8}.
\]
Since $a<1/2$, this part of the probability measure $\nu$ has mass at least $1/4$. Also $z>1/16$: indeed, by \eqref{D2uniform}, $a>3/7$, $f_m>6/5$ and $M+\eta_m<9/7$ (Appendix) give $w>55/49-15/14>1/32$.

Take a submeasure of $\nu$ of mass $1/4$ supported on $r\le1/\sqrt8$, and denote the mean of $v$ under its normalization by $\alpha\le1/16$. Jensen applied separately to this submeasure and its complement gives
\[
 \int\Psi_u(v)\dd\nu\ge
 \tfrac14\Psi_u(\alpha)+\tfrac34\Psi_u((4z-\alpha)/3).
\]
For fixed $z$, the right-hand side decreases as $\alpha$ increases to $1/16$, by convexity, since $\alpha\le1/16<z$. Thus we may take for $\rho$ the measure with mass $1/4$ at $1/16$ and mass $3/4$ at
\[
 b=\frac{4\min(z,17/64)-1/16}{3}\in[1/16,1/3].
\]
If $z\ge17/64$, the second condition of \eqref{dif} follows from
\[
 a\left(\tfrac14\Psi_0(1/16)+\tfrac34\Psi_0(1/3)\right)
 >\tfrac37\left(\tfrac{33}{128}+\tfrac94\log(3/2)\right)>\tfrac12 .
\]
Here $\Psi_0(1/16)\ge33/32$ and $\log(3/2)>152/375$.

For $z<17/64$, the supporting line to $\Psi_0$ at $1/3$ gives
\[
 a\left(\tfrac14\Psi_0(1/16)+\tfrac34\Psi_0(b)\right)
 \ge A a+B w,
\]
where
\[
 \ell=\log(3/2),\qquad
 B=\tfrac92-9\ell,\qquad A=\tfrac{33}{128}+\tfrac94\ell-\tfrac{17}{64}B .
\]
Both coefficients are positive. By \eqref{D2uniform} and \eqref{chordcomparison}, with $f=J_1$,
\[
 A D_1+B D_2-\frac f2>
 (A+\tfrac{10}{7}B)(\tfrac f{16}+q_m)
 +(\tfrac{25}{49}B-\tfrac12)f-B(M+\eta_m).
\]
The coefficient of $f$ is positive. For $m=4,5$ use $f\ge f_4>35/29$, and for $m=6,7$ use $f\ge f_6>31/25$. In both cases the right-hand side is positive by \eqref{angularM} in the Appendix. This verifies \eqref{dif}.

For $m=3$, the exact chord formula gives $a=(2f_6-1)/3>49/100$. In this case $J_1=2/\sqrt3>8/7$, and $M+\eta_3<9/7$ gives
\[
 w>\tfrac{10}{7}\tfrac{49}{100}+\tfrac{25}{49}-\tfrac98>\tfrac1{16}.
\]
Since $\Psi_0(z)\ge1+z/2$, we have $a\Psi_0(z)>1/2$. Choose the unique $z_0\in(0,z)$ satisfying $a\Psi_0(z_0)=1/2$ (recall $a<1/2$). Since $\Psi_0(1/3)=3\log(3/2)>1/(2a)$, $z_0<1/3$. Jensen and monotonicity give \eqref{dif} with $\rho$ the point mass at $z_0$. This completes the proof on $[2,4]$.

\subsection{A local bound for the characteristic function}\label{local3}
With $R=\sqrt3$, we claim that
\begin{equation}
 |K_m(r,\theta)|\le (1-r^2/16)^4\qquad(0\le r\le R).
 \label{kernel}
\end{equation}
Put $z=r^2/4\in[0,3/4]$. The right-hand side of \eqref{kernel} is $(1-z/4)^4$.

\sub{The case $m=4$}
Write $x=r\cos\theta$, $y=r\sin\theta$, $v=(x+y)/2$, and $w=(x-y)/2$. Then
$K_4=(\cos x+\cos y)/2=\cos v\cos w$. Since $v^2+w^2=r^2/2\le3/2$, both cosines are positive. The inequality $\cos t\le1-t^2/2+t^4/24\le(1-t^2/4)^2$ and the arithmetic--geometric mean inequality give
\[
 |K_4|\le (1-v^2/4)^2(1-w^2/4)^2
 \le(1-(v^2+w^2)/8)^4=(1-r^2/16)^4.
\]

\sub{The cases $m=3,5,6,7$}
Let $X=X_\theta$, let $X'$ be an independent copy, and put $Y=X-X'$. For these values of $m$, $\E X=0$, $\E X^2=1/2$, and $\E X^4=3/8$. Hence
\[
 |K_m|^2=\E\cos(rY),\quad \E Y^2=1,\quad \E Y^4=9/4,\quad
 \E Y^6=2\E X^6+30\E X^4\,\E X^2-20(\E X^3)^2 .
\]
For $m=3$, Cauchy--Schwarz gives $\E Y^6\ge(\E Y^4)^2/\E Y^2=81/16$; also $|Y|\le\sqrt3$ by the diameter of the triangle. For $m=5,6,7$, $\E X^3=0$ and $\E X^6\ge9/32$ by the same inequality applied to $X$. Thus $\E Y^6\ge99/16$ and $|Y|\le2$.

If $|Y|\le d_0$, the degree-eight Taylor upper bound for the cosine and $\E Y^8\le d_0^2\E Y^6$ give
\begin{align*}
 |K_m|^2
 &\le 1-2z+\tfrac32 z^2-\tfrac4{45}z^3\E Y^6(1-d_0^2 z/14)\\
 &\le 1-2z+\tfrac32 z^2-\tfrac9{20}z^3(1-3z/14).
\end{align*}
Here we used $\tfrac{11}{20}(1-2z/7)\ge\tfrac9{20}(1-3z/14)$ for $0\le z\le3/4$. The degree-four and degree-eight Taylor upper bounds hold on the whole real line by successive integrations of $1-\cos t\ge0$.

Subtracting the last polynomial from $(1-z/4)^8$ gives a quantity at least
\[
 z^2\left[\frac14-\frac{17z}{40}+
 \left(\frac{70}{256}-\frac{27}{280}\right)z^2-\frac{7z^3}{128}\right],
\]
since the sum of the omitted terms of degrees six through eight is nonnegative. The expression in brackets is decreasing on $[0,3/4]$ and positive at $z=3/4$. This proves \eqref{kernel}. For $m=5,6,7$ the stronger coefficient $11/20$ in the cubic term also gives
\begin{equation}\label{kernel3}
 |K_m(r,\theta)|\le(1-r^2/10)^{5/2}\qquad(0\le r\le\sqrt3).
\end{equation}
Indeed, subtracting $1-2z+3z^2/2-(11/20)z^3(1-2z/7)$ from $(1-2z/5)^5$ gives
\[
 z^2\left[\tfrac1{10}-\tfrac9{100}z
       +\left(\tfrac{16}{125}-\tfrac{11}{70}\right)z^2-\tfrac{32}{3125}z^3\right].
\]
The bracket is bounded below by $1/10-27/400-27/1600-27/5120>0$ on $[0,3/4]$.

\subsection{Comparison with the beta function for \texorpdfstring{$s\ge4$}{s at least 4}}\label{grandes}
For $s\ge4$, let $T_s=\int_{r>R}|K_m|^s\dd\mu$, and put $n=4$ for $m=3,4$ and $n=5/2$ for $m=5,6,7$. By \eqref{kernel} and \eqref{kernel3}, extending the comparison function to its zero at $r=2\sqrt n$,
\begin{equation}\label{beta}
 I_m(s)\ge\frac{\sqrt\pi}{2\sqrt n}
     \frac{\Gamma(ns+1)}{\Gamma(ns+1/2)}-T_s .
\end{equation}
Here the beta identity follows by integration by parts in the integral of $(1-(1-r^2/(4n))_+^{ns})/r^2$. By \eqref{wallisstrong} the beta term exceeds
\[
 \gamma\sqrt{s}+\frac{\gamma}{8n\sqrt{s}}.
\]
By Jensen's inequality, $\av{|K_m(r,\theta)|^4}_\theta\ge\varphi(r)^4$. Thus \eqref{angularL} gives
\[
 T_s\le T_4\le L_4(R)-J_2<\frac{541}{300}-J_2 .
\]
We show $T_4^2<(\gamma^2-\kap^2)/(4n)$, which implies
$T_4^2<\gamma(\gamma-\kap)/(2n)$. The chord bounds \eqref{chordcomparison}, together with $\pi>157/50$, suffice:
\begin{itemize}
 \item For $m=3$, $T_4<2/25$ and $\gamma^2-\kappa_3^2>1/9$.
 \item For $m=4$, $f_4>35/29$ and $f_4^2=(3+2\sqrt2)/4$ give $T_4<1/17$ and $\gamma^2-\kappa_4^2>1/18$ (use $\sqrt2<99/70$).
 \item For $m=5$, $f_5^2=(16x+12)/25$ with $8/5<x<13/8$ (see the Appendix). Thus $f_5>49/40$, $f_5^2<38/25$, whence $T_4<1/25$ and $\gamma^2-\kappa_5^2>1/40$.
 \item For $m=6$, $31/25<f_6<56/45$ follows from $43/25<\sqrt3<26/15$. Hence $T_4<1/40$ and $\gamma^2-\kappa_6^2>1/100$.
 \item For $m=7$, write $p(x)=x^3-x^2-2x+1$. Since $p(9/5)=-1/125$ and $p'\le5$ on $[9/5,11/6]$, its root $x=2\cos(\pi/7)$ satisfies $x>9/5+1/625$. The identity $49 f_7^2=16x^2+16x-4$ then gives $f_7>1001/800$. Thus $T_4<1/80$, while $\gamma^2-\kappa_7^2>1/625$ by Section~\ref{candidatos}.
\end{itemize}
In each case the square of the tail bound is smaller than the stated gap divided by $4n$.
The arithmetic--geometric mean inequality gives
\[
 I_m(s)-\kap\sqrt{s}>
 (\gamma-\kap)\sqrt{s}+\frac{\gamma}{8n\sqrt{s}}-T_4>0 .
\]
Together with Section~\ref{shortscalar}, this proves Proposition~\ref{smallscalar}.\hfill$\square$

\subsection{A radial lower bound for a dominant coefficient}\label{radial3}
By \eqref{amgm} and Proposition~\ref{smallscalar}, $M_m(a)\ge\kap\|a\|_2$ whenever $\max_j |a_j|^2\le\|a\|_2^2/2$. For a dominant coefficient we use a polynomial lower bound for the angular mean, with equality at zero and one. Its fourth- and sixth-degree terms are chosen so that the moment estimates in the next subsection combine to give a nonnegative remainder.
\begin{lema}\label{minor}
Let $G_m(r)=m^{-1}\sum_{k=0}^{m-1}|1-r\omega^k|$, $\beta=f_m-1$, $d=(1-3\beta)/18$, and
\[
 P(r)=1+(\beta-4d)r^2+5dr^4-dr^6 .
\]
If $\xi$ is an $m$-Steinhaus variable, $r\ge0$, and $|\lambda|=1$, then
\begin{equation}
 \E|1-r\lambda\xi|\ge G_m(r)\ge P(r).
 \label{angular}
\end{equation}
Equality in the first inequality holds precisely when $r=0$ or $\lambda\in\Om$, and in the second precisely when $r\in\{0,1\}$.
\end{lema}
\begin{proof}
For the first inequality, write $\sqrt{1-z}=1-\sum_{j\ge1}c_jz^j$, where $c_1=1/2$ and $c_{j+1}=c_j(2j-1)/(2j+2)>0$. The series converges absolutely for $|z|\le1$, since $\sum c_j=1$ by letting $z\uparrow1$. Apply it with $z=2r\operatorname{Re}(\lambda\xi)/(1+r^2)$, taking out the factor $\sqrt{1+r^2}$. On expanding $(\lambda\xi+\overline{\lambda\xi})^j/2^j$, only frequencies divisible by $m$ survive averaging, with positive coefficients. Each moment of $\operatorname{Re}(\lambda\xi)$ is therefore maximal at $\lambda=1$. If $r>0$, equality in the resulting bound requires equality for the term $j=m$, which forces $\lambda^m=1$; this condition also suffices.

Put $h=1/\sqrt2$. For $0<r\le h$, \eqref{chordg} with $k=1$ gives
\[
 \frac{G_m(r)-P(r)}{r^2}\ge
 \frac14-\beta+\frac74d-\frac{2c_mh^{m-2}}{1-h^m}
 =\frac{25}{72}-\frac{31}{24}\beta-\frac{2c_mh^{m-2}}{1-h^m}.
\]
The sequence $e_m=2m^2c_m h^{m-2}/(1-h^m)$ is decreasing for $m\ge3$, for
\[
 \frac{e_{m+1}}{e_m}
 <h\left(1+\frac1{2m}-\frac1{2m^2}\right)<1.
\]
For $m\ge4$, $e_m\le e_4=5/6$; using $\beta\le4/\pi-1-\pi/(3m^2)$ we get
\[
 \frac{G_m(r)-P(r)}{r^2}\ge
 \frac{25}{72}-\frac{31}{24}\left(\frac4\pi-1\right)
       +\frac{31\pi/72-5/6}{49}>0,
\]
where the last inequality follows already from $\pi>157/50$. For $m=3$, $\beta=2/\sqrt3-1$ and the lower bound is
$101/63-31\sqrt3/36-\sqrt2/14>0$.

We next use the geometry of the chords to obtain a quadratic improvement of the supporting line at $1$. For $1\le k\le m-1$ let $s_k=|1-\omega^k|$. Since
\[
 |1-r\omega^k|^2= r s_k^2+(1-r)^2,
\]
subtracting $(1+r)s_k/2$ and rationalizing gives
\[
 |1-r\omega^k|-\frac{1+r}{2}s_k
 \ge\frac{(1-r)^2}{4}\left(1-\frac{s_k^2}{4}\right)
 \qquad(0\le r\le1).
\]
Here the denominator after rationalization is at most $2(1+r)\le4$. Averaging and using $m^{-1}\sum s_k^2=2$ gives
\[
 G_m(r)\ge Q_m(r):=
 f_m+(f_m/2-1/m)(r-1)+C_m(1-r)^2,
 \qquad C_m=\frac14\left(\frac12-\frac1m\right).
\]
The difference $Q_m(h)-P(h)$, divided by $1-h$, is
\[
 (h+1/2)f_m+1/m-(1+h)
       +\frac74(1+h)d+C_m(1-h).
\]
Substituting $d=(4-3f_m)/18$ makes the coefficient of $f_m$ equal to $(17h+5)/24>0$. Since $f_m=2x\cot(\pi x/2)$ for $x=1/m$ is concave in $x$, this expression is concave on $1/7\le x\le1/3$. Indeed, the second derivative of $2x\cot(\pi x/2)$ is $2\pi\csc^2 t\,(t\cot t-1)<0$, where $t=\pi x/2$. At the endpoints, use $f_3>8/7$ and $f_7>5/4$. The latter follows from $x_7=2\cos(\pi/7)>9/5$ and $49f_7^2=16x_7^2+16x_7-4$, as in the chord calculation in the Appendix. The resulting lower bounds at $m=3,7$ are, respectively,
\[
 \frac1{504}+\frac{79\sqrt2}{1008},
 \qquad \frac{373\sqrt2-478}{4032},
\]
both positive. Thus $Q_m(h)>P(h)$. On $[h,1]$,
\[
 P''(r)=2(\beta-4d)+30dr^2(2-r^2)>2\beta>2C_m.
\]
Since $Q_m(1)=P(1)$, concavity of $Q_m-P$ gives strict inequality for $h\le r<1$.

For $r>1$, use $G_m(r)=rG_m(1/r)$. Writing $v=r+r^{-1}-2\ge0$, the reciprocal difference is
\[
 \frac{rP(1/r)-P(r)}{r-1}
 =d\left[6-\left(5+\frac1{3d}\right)v+42v^2
                      +39v^3+11v^4+v^5\right].
\]
Since $\beta<63/250$, $d>1/75$. The quadratic in brackets is strictly positive, because $5+1/(3d)<30$ and $30^2<4\cdot6\cdot42$. Thus $G_m(r)>P(r)$ for $r>1$. Equality holds at $r=0,1$.
\end{proof}

\subsection{The sixth moment and equality}\label{sixth}
Suppose that $|a_1|^2\ge\sum_{j>1}|a_j|^2$ and $a_1\ne0$. Divide the sum by $a_1$, put $b_j=a_j/a_1$ for $j>1$, and write
\[
 S=\sum_{j>1}b_j\xi_j,\quad Z=|S|^2,\quad
 t=\sum_{j>1}|b_j|^2\le1,\quad B=\sum_{j>1}|b_j|^4,\quad C=\sum_{j>1}|b_j|^6 .
\]
Condition on $S$. By $|\xi_1+S|=|1+\xi_1\overline S|$ and \eqref{angular},
\begin{equation}
 \E|\xi_1+S|\ge \E G_m(|S|)\ge\E P(|S|).
 \label{conditional}
\end{equation}

\sub{The additional term when $m=3$}
Independence gives $\E Z=t$ and $\E Z^2=2t^2-B$. In the sixth moment, a monomial has nonzero expectation only if the conjugate and nonconjugate exponents agree modulo $m$ in each coordinate. When the exponents coincide, the multiplicity patterns $3$, $2+1$, and $1+1+1$ contribute $C$, $9(tB-C)$, and $6(t^3-3tB+2C)$, respectively. The only additional terms occur for $m=3$ and have the form $b_i^3\overline{b_j}^3$ with $i\ne j$. Hence
\[
 \E Z^3=6t^3-9tB+4C+
 \mathbf1_{\{m=3\}}\left(\left|\sum_{j>1}b_j^3\right|^2-C\right)
 \le6t^3-5tB .
\]
Here $C\le tB$ and $|\sum b_j^3|^2\le tB$ by Cauchy--Schwarz.

\sub{Comparison of the moments}
Since $t^2\ge B$ and $0\le t\le1$, the definition of $P$ yields
\begin{align*}
 \E P(|S|)&\ge 1+(\beta-4d)t+5d(2t^2-B)-d(6t^3-5tB)\\
 &=P(\sqrt t)+5d(1-t)(t^2-B)\ge P(\sqrt t).
\end{align*}
The derivative of $P(\sqrt t)$ with respect to $t$ is $\beta-4d+10dt-3dt^2\le\beta+3d=\beta/2+1/6<f_m/4$, since $\beta<1/3$. On the other hand, the derivative of $f_m\sqrt{(1+t)/2}$ is at least $f_m/4$. The two functions agree at $t=1$. It follows that
\[
 \E|\xi_1+S|\ge P(\sqrt t)\ge f_m\sqrt{(1+t)/2}=\kap\sqrt{1+t}.
\]
More precisely, the difference of the two derivatives is bounded above by
$\beta+3d-f_m/4=-(1-3\beta)/12=-3d/2$. Integrating from $t$ to $1$ gives
\begin{equation}\label{dominant-deficit}
 P(\sqrt t)-f_m\sqrt{(1+t)/2}\ge\frac{3d}{2}(1-t).
\end{equation}
In particular, for a normalized vector $\|a\|_2=1$ with $|a_1|^2\ge1/2$, multiplying by $|a_1|$ gives
\[
 M_m(a)-\kap\ge\frac{3d}{2}\frac{2|a_1|^2-1}{|a_1|}.
\]

\sub{Equality}
In \eqref{amgm}, the scalar inequality is strict if some $p_j<1/2$. In the dominant case, equality requires $t=1$ and, by \eqref{conditional}, $|S|\in\{0,1\}$ almost surely. Since $\E Z=1$, we have $Z=1$ almost surely, so $1=\E Z^2=2-B$. Thus $B=t^2$, which leaves exactly one nonzero $b_j$, with $|b_j|=1$. The first equality in \eqref{angular} then requires $-b_j\in\Om$. Conversely, such pairs attain equality in \eqref{cot}. This proves Theorem~\ref{main} for $3\le m\le7$.

\section{The Gaussian regime}\label{gauss}
We now assume the moment conditions \eqref{mom}, which include the uniform distributions on the $m$th roots of unity for $m\ge8$. Until the proof of stability in Section~\ref{provaest}, we work with a single random variable $\xi$ satisfying these conditions, and use $K,I,F$ as defined in Section~\ref{four}.

\begin{prop}\label{bigscalar}
Under the moment conditions \eqref{mom},
\begin{equation}\label{scalar}
 F(s)\ge\gamma+\frac{\eps}{s}\qquad(s\ge2),
\end{equation}
with strict inequality for $s>2$.
\end{prop}
The comparison with $\gamma$ requires an estimate sensitive to the exponent $s$, rather than the uniform bound $T_s\le T_4$ used in Section~\ref{grandes}. We derive a recurrence for the tail integrals and estimate the central part separately.

\subsection{An eight-point quadrature}\label{oito}
Set
\[
 e=f_8-\frac54,\qquad d=\frac9{5000},\qquad c=e+d.
\]
\begin{lema}\label{octogono}
For $r\ge0$, $|\lambda|=1$, and $\xi$ satisfying \eqref{mom},
\begin{equation}\label{ang}
 \E|1-r\lambda\xi|\ge G_8(r):=\frac18\sum_{k=0}^7|1-r e^{\pi i k/4}|
 \ge 1+\frac{r^2}{4}+cr^4-dr^6.
\end{equation}
In the first inequality with $r=1$, equality holds precisely when $\lambda\xi$ is uniform on $\Omega_8$.
\end{lema}
\begin{proof}
Put $X=\operatorname{Re}(\lambda\xi)$. For every polynomial $P$ of degree at most seven, $\E P(X)$ equals the average of $P(\cos(\pi k/4))$ over the eight vertices, by expanding the powers of $(\lambda\xi+\overline{\lambda\xi})/2$ and using \eqref{mom}.

For $r>0$, $r\ne1$, interpolate $g_r(x)=\sqrt{1+r^2-2rx}$ on $[-1,1]$ by a Hermite polynomial $P_r$ of degree at most seven. Prescribe values at the endpoints and values and first derivatives at the three points $-1/\sqrt2,0,1/\sqrt2$. Away from the nodes, the remainder is
\[
 g_r(x)-P_r(x)=\frac{g_r^{(8)}(\eta)}{8!}(x^2-1)x^2(x^2-1/2)^2>0
\]
for some $\eta\in(-1,1)$, since $g_r^{(8)}<0$. Averaging $P_r$ gives $G_8(r)$. As $r\to1$, the interpolation data converge, and $-g_r^{(8)}$ is bounded below by a positive constant on $(-1,1)$ for $1/2\le r\le3/2$, $r\ne1$. Thus the inequality and its strictness away from the nodes persist at $r=1$. Equality requires $\lambda\xi\in\Omega_8$ almost surely, and the seven vanishing moments then force equal masses by the discrete Fourier transform on $\Omega_8$. The case $r=0$ is immediate.

For $0\le r\le1$, put $x=r^2$, $h=\sqrt{1+x}-1$, $h_0=\sqrt2-1$ and $L=\sqrt{2+2x+2\sqrt{1+x^2}}$. Pairing the vertices gives $4G_8(r)=2+h+L$. Let $a=1+4e/h_0^2$. We have $1<a<5/4$ by \eqref{f8lower} and $h_0^2>1/6$. We claim that
\[
 L\ge2+h+ah^2.
\]
Writing $p(h)=4a-1+2ah+a^2h^2$ and $x=h(2+h)$, squaring twice reduces the claim to
\[
 4(2+h)^2-4p(h)-h^2p(h)^2\ge0.
\]
The expression on the left is concave for $h\ge0$: all coefficients of degree at least two are nonpositive. At zero it equals $20-16a>0$, and at $h=h_0$ it vanishes by $G_8(1)=f_8$ and the definition of $a$. Hence the claim holds on $[0,h_0]$ and
\[
 G_8(r)\ge1+\frac{x}{4}+e\frac{h^2}{h_0^2}.
\]
The function $(2+h)^2(c-dh(2+h))$ is increasing on this interval, since its derivative is
\[
 2(2+h)\big[c-d(2+h)(1+2h)\big]>0
\]
by $c-d(3+\sqrt2)=e-d(2+\sqrt2)>0$, using \eqref{f8lower}. Its value at $h_0$ is $e/h_0^2$. This proves $e h^2/h_0^2\ge cx^2-dx^3$.

Write $P_8(r)=1+r^2/4+cr^4-dr^6$. For $r>1$ use $G_8(r)=rG_8(1/r)$ and put $v=r+r^{-1}-2$. Direct expansion gives
\begin{align*}
 \frac{rP_8(1/r)-P_8(r)}{r-1}
 &=dv^5+11dv^4+(43d-e)v^3+(70d-7e)v^2\\
 &\quad +(41d-14e-1/4)v+4d-7e+1/4.
\end{align*}
Using $v^k\ge kv-(k-1)$ for $k=3,4,5$ bounds this below by
\[
 (70d-7e)v^2+(219d-17e-1/4)v+1/4-119d-5e>0.
\]
All three coefficients are positive by $683/10^5<e<684/10^5$ and $d=9/5000$. This proves \eqref{ang} for every $r\ge0$.
\end{proof}
Conditioning on an independent copy $\xi'$ gives
\begin{equation}\label{two}
 I(2)=\E|\xi-\xi'|\ge G_8(1)=f_8.
\end{equation}

\subsection{The Helmholtz equation and the tail integral}\label{exterior}
For the rest of this section let $R=4/\sqrt3$. For $s\ge2$ set
\[
 T_s=\int_R^\infty\av{|K(r,\theta)|^s}_\theta\frac{\dd r}{r^2}
 =\frac1{2\pi}\int_{|x|\ge R}|K(x)|^s |x|^{-3}\dd x .
\]
\sub{The boundary estimate}
For $X=\operatorname{Re}(e^{-i\theta}\xi)$, \eqref{mom} gives vanishing odd moments through order seven,
$\E X^2=1/2$, $\E X^4=3/8$, $\E X^6=5/16$, and
$\E X^8\le(70+2)/256=9/32$. Put
\[
 Q(y)=1-y+y^2/4-y^3/36,\qquad q(r)=Q(r^2/4),\qquad p(y)=Q(y)+y^4/560.
\]
The Taylor remainders for $e^{irX}$ after degree seven and for $iXe^{irX}$ after degree six, with $y=r^2/4$, give for $r>0$
\begin{equation}
 |K-q(r)|\le y^4/560,\qquad |\partial_r K-q'(r)|\le8y^4/(560r).
 \label{taylor}
\end{equation}
The degree-six Taylor lower bound for the cosine, obtained by successive integrations of $1-\cos t\ge0$, also gives $\operatorname{Re} K\ge q(r)$. On $[0,R]$, $q$ is decreasing and positive. At $r=R$, $q(R)=11/243\in(1/24,1/20)$ and $q'(R)=-26/(27\sqrt3)<-1/2$. The remainders in \eqref{taylor} are at most $16/2835<1/160$ and $32\sqrt3/2835<1/50$. Consequently $|K|<1/16$ and
\[
 \operatorname{Re}(\overline K\,\partial_r K)
 <-\frac1{48}+\frac1{800}<-\frac1{64}.
\]
Using $\partial_r |K|^s=s|K|^{s-2}\operatorname{Re}(\overline K\,\partial_r K)$ on this circle, where $\operatorname{Re}K>0$, we obtain for $U=|K|^s$, $s\ge2$,
\[
 -\partial_r U/U>8>3/R\quad\text{at }r=R.
\]

\sub{A recurrence for the tail}
Differentiation under the expectation and $|\xi|=1$ give the Helmholtz equation $\Delta K=-K$. The functions $1,\sqrt2\operatorname{Re}\xi,\sqrt2\operatorname{Im}\xi$ are orthonormal in $L^2$ by \eqref{mom}. Since $\partial_{x_\ell}K=i\E[\xi^{[\ell]}e^{i\langle x,\xi\rangle}]$, where $\xi^{[\ell]}$ denotes the $\ell$th real coordinate of $\xi$, Bessel's inequality applied to $e^{i\langle x,\xi\rangle}$ yields
$|K|^2+2|\nabla K|^2\le1$. For $s\ge4$,
\begin{align*}
 \Delta U
 &= -s|K|^s+s|K|^{s-2}|\nabla K|^2
  +s(s-2)|K|^{s-4}|\operatorname{Re}(\overline K\nabla K)|^2\\
 &\le \tfrac{s}{2}\big[(s-1)|K|^{s-2}-(s+1)|K|^s\big].
\end{align*}
We used $|\operatorname{Re}(\overline K\nabla K)|^2\le |K|^2|\nabla K|^2$. The inequality extends to the zeros of $K$ by continuity. Let $w(x)=|x|^{-3}$, so $\Delta w=9|x|^{-5}$. The outward unit normal on the inner boundary of the annulus $R<|x|<L$ is $-e_r$. Green's second identity, followed by passage to the limit as $L\to\infty$, gives
\[
 \int_{|x|>R} w\Delta U\dd x
 =\int_{|x|>R}9|x|^{-5}U\dd x+
 R^{-3}\int_{|x|=R}(-\partial_r U-3U/R)\dd\sigma\ge0 .
\]
The outer boundary term is $O_s(L^{-2})$ because $U$ and $\nabla U$ are bounded. Integrating the preceding bound for $\Delta U$ against $w$ gives
\begin{equation}
 T_s\le\frac{s-1}{s+1}T_{s-2}\qquad(s\ge4).
 \label{rec}
\end{equation}
\sub{Interpolation for real exponents}
By Jensen's inequality, $\av{|K(r,\theta)|^2}_\theta\ge\varphi(r)^2$. The bounds \eqref{two}, \eqref{f8lower} and \eqref{refinedL2} in the Appendix imply
\[
 T_2\le L_2(R)-I(2)<\frac{129633}{10^5}-\frac{125683}{10^5}
 =\frac{79}{2000}.
\]
For an even integer $k\ge2$ and $k\le s\le k+2$, H\"older's inequality and \eqref{rec} yield
\[
 \sqrt{s}\,T_s\le \sqrt{s}\,T_k
 \left(\frac{k+1}{k+3}\right)^{(s-k)/2}.
\]
The factor multiplying $T_k$ is decreasing in $s$: its logarithmic derivative is $1/(2s)-\tfrac12\log((k+3)/(k+1))<0$, since
$\log((k+3)/(k+1))>2/(k+2)\ge1/k$ by $\log x>2(x-1)/(x+1)$ for $x>1$. In particular, for $2\le s\le4$,
\begin{equation}\label{tailshort}
 T_s\le T_2(3/5)^{(s-2)/2},
 \qquad \sqrt{s}\,T_s<\frac{79\sqrt{s}}{2000}(3/5)^{(s-2)/2},
\end{equation}
and the last bound is decreasing. For $s\ge4$, applying the same comparison successively on intervals of length two gives
\begin{equation}\label{tail}
 \sqrt{s}\,T_s\le2T_4\le\frac65 T_2<\frac{237}{5000}.
\end{equation}

\subsection{A strict interpolation of the tails}\label{strict-tail}
On the interval $E=[11/4,17/4]$ we claim that
\begin{equation}\label{band}
 |K(r,\theta)|^2<\frac15,\qquad
 W_E:=\int_E\av{|K(r,\theta)|^2}_\theta\,\frac{\dd r}{r^2}>\frac{13}{1000}.
\end{equation}
To see this, put $y=r^2/4$ and $Q_j(y)=\sum_{k=0}^j(-y)^k/(k!)^2$. The cosine Taylor bounds give $Q_7(y)\le\varphi(r)\le Q_6(y)$. Both polynomials are convex on $[121/64,289/64]$: their second derivatives are bounded below by $1/2-y/6+y^2/48-y^3/720$, a decreasing polynomial positive at $289/64$. The tangent to $Q_7$ at $11/3$ is greater than $-41/100$ throughout the interval (substitute its two endpoints). At $r=11/4,13/4,15/4,17/4$, the values of $Q_6(r^2/4)$ are less than, respectively, $-16/100,-33/100,-40/100,-36/100$. Thus $\varphi<0$ there by the chords of $Q_6$ in the variable $y$.

For $r\in E$, expansion of $e^{ir\cos\theta}$ in its Fourier series gives
\[
 |K(r,\theta)-\varphi(r)|\le2\sum_{k\ge8}\frac{(r/2)^k}{k!}
 \le\frac83\frac{(17/8)^8}{8!}<\frac7{250}.
\]
Indeed the moments through order seven vanish and the modulus of the Fourier coefficient of order $k\ge8$ is at most $(r/2)^k/k!$, by the alternating series with terms $(r/2)^{k+2j}/[j!(k+j)!]$. Hence $|K|<41/100+7/250=219/500<1/\sqrt5$.

For the second assertion of \eqref{band}, Jensen gives $W_E\ge\int_E\varphi(r)^2\dd r/r^2$. On each of the three subintervals with the above endpoints, $-\varphi(r)$ exceeds the linear interpolation in $r^2$ of the positive numbers $16/100,33/100,40/100,36/100$. Integrating each squared affine function of $r^2$ against $\dd r/r^2$ gives
\[
 W_E>\frac{20389}{6177600}+\frac{703}{130000}+
 \frac{9311}{2040000}=\frac{268049}{20196000}>\frac{13}{1000}.
\]
This proves \eqref{band}.

Let $0\le p\le1$, $s=2+2p$, and $\alpha=(3/5)^p$. The tangent to $x^p$ at $x=3/5$ is an upper bound on $[0,1]$, and on $[0,1/5]$ its excess over $x^p$ is at least
\[
 g(p)=\alpha\left(1-3^{-p}-\frac23p\right)\ge0.
\]
Apply this inequality with $x=|K|^2$, integrate against $|K|^2\dd r\dd\theta/(2\pi r^2)$ on $r\ge R$, and use $T_4\le(3/5)T_2$ and \eqref{band}. For $p=0$ the assertion follows by continuity. We obtain
\begin{equation}\label{improvedtail}
 T_{2+2p}\le\alpha T_2-\frac{13}{1000}g(p).
\end{equation}

\subsection{The interval \texorpdfstring{$2\le s\le3$}{2 to 3}}\label{gauss-short}
Put $s=2+u$, $0\le u\le1$, $\alpha=(3/5)^{u/2}$, and
\[
 C(s)=\frac1R+\int_0^R (1-\av{|K(r,\theta)|^s}_\theta)\frac{\dd r}{r^2}.
\]
Since $I(s)=C(s)-T_s$, \eqref{improvedtail} gives
\begin{equation}\label{endpointinterpolation}
 I(2+u)\ge \alpha I(2)+(1-\alpha)C(2)+C(2+u)-C(2)+\tfrac{13}{1000}g(u/2).
\end{equation}
Thus the lower bound for $I(2)$ retains its full strength at $u=0$. On $[0,R]$, by \eqref{taylor}, we have $0<Q(y)\le |K(r,\theta)|\le p(y)\le1$, with $y=r^2/4$ and $p(y)$ as in the boundary estimate. Define
\[
 D_k=\int_0^R Q(y)^2(1-p(y))^k\frac{\dd r}{r^2}\qquad(1\le k\le6).
\]
For $0\le u\le1$ let $c_1(u)=u$ and $c_{k+1}(u)=c_k(u)(k-u)/(k+1)$. The binomial series gives
\[
 C(2+u)-C(2)
 =\int_0^R\av{|K|^2(1-|K|^u)}_\theta\,\frac{\dd r}{r^2}
 \ge\sum_{k=1}^6 c_k(u)D_k.
\]
The beta integral comparisons in the Appendix give
\begin{equation}\label{Dkvalues}
 C(2)>\frac{129627}{10^5},\qquad
 (D_1,\ldots,D_6)>10^{-6}(272650,40080,13540,6180,3320,1980),
\end{equation}
where the second inequality is coordinatewise. Write $\lambda=\tfrac12\log(5/3)$ and $\mu=\tfrac12\log 3$. The series $\tfrac12\log((1+x)/(1-x))=\sum_{j\ge0} x^{2j+1}/(2j+1)$ at $x=1/4$ and $x=1/2$ gives
\[
 \frac{2554}{10^4}<\lambda<\frac{256}{10^3},\qquad
 \frac{5493}{10^4}<\mu<\frac{11}{20}.
\]
Using $1-e^{-w}\ge w-w^2/2$ and $e^{-w}\ge1-w$ for $w\ge0$, we get
\begin{align*}
 1-\alpha&\ge \frac{2554}{10^4}u-\frac{33}{1000}u^2,\\
 g(u/2)&\ge \left(1-\frac{256}{1000}u\right)
 \left[\left(\frac{5493}{10^4}-\frac13\right)u-\frac{121}{800}u^2\right].
\end{align*}
The factors in the last expression are nonnegative on $[0,1]$.
By \eqref{two}, \eqref{f8lower}, \eqref{Dkvalues} and \eqref{endpointinterpolation}, $I(2+u)\ge f_8+P(u)$, where
\begin{align*}
 P(u)&=\frac{3943}{10^5}\left(\frac{2554}{10^4}u-\frac{33}{1000}u^2\right)
 +10^{-6}\sum_{k=1}^6 d_kc_k(u)\\
 &\quad+\frac{13}{1000}\left(1-\frac{256}{1000}u\right)
 \left[\left(\frac{5493}{10^4}-\frac13\right)u-\frac{121}{800}u^2\right],
\end{align*}
and $(d_1,\ldots,d_6)=(272650,40080,13540,6180,3320,1980)$.

Put $A_0=\sqrt2\gamma$ and $B_0=f_8-A_0=\eps/\sqrt2$. The desired bound for $I$ equals
\[
 \gamma\sqrt{2+u}+\frac{\eps}{\sqrt{2+u}}
 =A_0(1+u/2)^{1/2}+B_0(1+u/2)^{-1/2}.
\]
Its value at $u=0$ is $f_8$. By \eqref{f8lower}, \eqref{eps-bounds}, $A_0<1253315/10^6$ and $B_0>3515/10^6$. The alternating binomial series therefore bound the displayed expression by $f_8+H(u)$, where
\[
 H(u)=\frac{1253315}{10^6}\sum_{k=1}^5\binom{1/2}{k}(u/2)^k
 +\frac{3515}{10^6}\sum_{k=1}^4\binom{-1/2}{k}(u/2)^k.
\]
Here the second sum is nonpositive on $[0,1]$, which explains the lower bound used for $B_0$. Comparing coefficients gives, for $0<u\le1$,
\begin{align*}
 10^6\,\frac{P(u)-H(u)}{u}
 &>170+3071u-3763u^2+2231u^3-1003u^4-3u^5\\
 &\ge170+u(3071-3763u+1225u^2)>0.
\end{align*}
The quadratic in the last expression is decreasing on $[0,1]$ and has value $533$ at $1$. This proves \eqref{scalar}, strictly for $2<s\le3$.

\subsection{A beta comparison for the central integral}\label{niveis}
Set $B(r,\theta)=|K(r,\theta)|\mathbf1_{\{r\le R\}}$ and
\[
 y=r^2/4,\qquad A(r)=(1-y/2)_+^2,\qquad \delta(y)=y^3/40 .
\]
By \eqref{taylor}, $B\le(A-\delta)_+$ for $0\le y\le2$, since $1/36-y/560\ge1/40$ for $y\le4/3$. Both $A$ and $B$ vanish beyond this interval.

Let
\[
 J(s)=\int_0^\infty\frac{1-A(r)^s}{r^2}\dd r
     =\frac{\sqrt\pi}{\sqrt8}\frac{\Gamma(2s+1)}{\Gamma(2s+1/2)}.
\]
Integration by parts gives the last identity, as in \eqref{beta}. By \eqref{wallisstrong},
\begin{equation}\label{betagain}
 \sqrt{s}\,(J(s)-\gamma\sqrt{s})>\frac{\gamma}{16}\qquad(s\ge2).
\end{equation}
On $3\le s\le4$, the refined estimate \eqref{gammarefined} gives, with $t=1/4+1/[32(2s+1/2)]$,
\[
 \sqrt{s}\,(J(s)-\gamma\sqrt{s})>
 \frac{\gamma}{4/t+1/(2s)}
 \ge\frac{10\gamma}{159}.
\]
Indeed $4/t+1/(2s)=16-(16s-5)/[2s(16s+5)]\le16-1/10$, since $32s^2-150s+50\le -22s+50<0$ on this interval.

\subsection{The improvement over the beta comparison}\label{integrlevels}
For $k\ge1$ and $t\ge0$ write
\[
 M_k(t)=\int_0^{\sqrt8} A(r)^t y^k\frac{\dd r}{r^2}
       =\frac{2^{k-1/2}}4\,\mathrm B(k-1/2,2t+1).
\]
Here $\mathrm B$ denotes the beta function; for $t=0$ the factor $A^t$ is identically one. Set
\[
 G(s)=\sqrt{s}\int_0^\infty
            \frac{A(r)^s-\av{B(r,\theta)^s}_\theta}{r^2}\dd r.
\]
For $a\ge0$, $h\ge0$ and $s\ge2$,
\[
 a^s-(a-h)_+^s\ge s a^{s-1}h-\tfrac12s(s-1)a^{s-2}h^2 .
\]
For $0\le h\le a$ this is Taylor's formula; for $h\ge a$ the quadratic on the right is decreasing and is at most $a^s$ at $h=a$ (the case $a=0$ follows by continuity). With $h=\delta(y)$, integration gives
\[
 G(s)\ge V(s)(1-W(s)),\qquad
 V(s)=\frac{s^{3/2}}{40}M_3(s-1),\qquad
 W(s)=\frac{s-1}{80}\frac{M_6(s-2)}{M_3(s-1)} .
\]
The beta recurrence simplifies the last quotient to
\[
 W(s)=\frac{63}{32(2s-3)(2s+3/2)} .
\]
Moreover, using $M_3(s-1)=3J(s-1)/[(2s-3/2)(2s-1/2)(2s+1/2)]$ and $J(s-1)>\gamma\sqrt{s-7/8}$ by \eqref{wallisstrong}, we obtain, with $x=2s-3$,
\[
 V(s)>\frac{3\gamma}{160}\,
 \frac{\sqrt{1-7/(8s)}}{x+3/2}.
\]
Here we used $(x+3)^2>(x+5/2)(x+7/2)$.

For $3\le s\le4$, $3\le x\le5$, so $\sqrt{1-7/(8s)}>5/6$, $1-W(s)>9/10$ and $x+3/2\le13/2$. Consequently
\[
 G(s)>\frac{9\gamma}{4160}\qquad(3\le s\le4).
\]
Finally,
\[
 s(F(s)-\gamma)=\sqrt{s}\,(J(s)-\gamma\sqrt{s})+G(s)-\sqrt{s}T_s.
\]
For $3\le s\le7/2$ we have $1/2\le p=(s-2)/2\le3/4$. The concavity of $1-3^{-p}-(2/3)p$ and its values at the two endpoints show that it is greater than $1/20$ throughout this interval (use $3^{-1/2}<3/5$ and $3^{-3/4}<9/20$). As $\alpha\ge3/5$, $g(p)>3/100$. By the monotonicity in \eqref{tailshort} and \eqref{improvedtail},
\[
 \sqrt{s}T_s<
 \frac{79}{2000}\frac{671}{500}
 -\frac{17}{10}\frac{13}{1000}\frac3{100}.
\]
Together with the above bounds on $J$ and $G$, this gives
\[
 s(F(s)-\gamma)>
 \frac{4431}{5000}\left(\frac{10}{159}+\frac9{4160}\right)
 -\frac{79}{2000}\frac{671}{500}
 +\frac{17}{10}\frac{13}{1000}\frac3{100}>\frac{51}{10^4}.
\]
For $7/2\le s\le4$, use $\sqrt{7/2}(3/5)^{3/4}<13/10$ in \eqref{tailshort} to obtain
\[
 s(F(s)-\gamma)>
 \frac{4431}{5000}\left(\frac{10}{159}+\frac9{4160}\right)
 -\frac{79}{2000}\frac{13}{10}>\frac{51}{10^4}.
\]
For $s\ge4$, $G(s)\ge0$, so \eqref{betagain} and \eqref{tail} give
\[
 s(F(s)-\gamma)>\frac{4431}{80000}-\frac{237}{5000}
 =\frac{639}{80000}>\frac{51}{10^4}.
\]
By \eqref{eps-bounds}, these complete the proof of \eqref{scalar}, including the strict inequality for $s>2$.\hfill$\square$

\subsection{Proof of Theorem~\ref{stab}}\label{provaest}
By homogeneity assume $\sum_j|a_j|^2=1$. Omit the zero coefficients and rearrange so that $\rho=|a_1|=\max_j|a_j|$. Write $M=\E|\sum_j a_j\xi_j|$. If $\rho\le1/\sqrt2$, take $q_j=|a_j|^2$ in \eqref{weights} and use \eqref{scalar} to obtain
\[
 M\ge\sum_j |a_j|^2 F^{(j)}(|a_j|^{-2})
 \ge\gamma+\eps\sum_j|a_j|^4.
\]

Suppose now that $\rho\ge1/\sqrt2$. Put $S=\sum_{j>1}a_j\xi_j$, and normalize the remaining coefficients by $\rho$:
\[
 t=\frac{1-\rho^2}{\rho^2}\in[0,1],\qquad
 b_j=a_j/\rho,\qquad B=\sum_{j>1}|b_j|^4\le t^2.
\]
By independence and \eqref{mom}, the second, fourth and sixth moments of $|S|/\rho$ are, as in Section~\ref{sixth},
\[
 t,\qquad 2t^2-B,\qquad 6t^3-9tB+4\sum_{j>1}|b_j|^6\le6t^3-5tB.
\]
Recall $c=e+d$, $d=9/5000$ and $e=f_8-5/4$. Conditioning on $S$ and applying \eqref{ang} with radius $|S|/\rho$ and phase determined by $a_1$ and $S$, we obtain
\begin{equation}\label{dom8}
 \frac{M}{\rho}\ge1+\frac{t}{4}+c(2t^2-B)-d(6t^3-5tB).
\end{equation}
Since $\rho=(1+t)^{-1/2}$, it remains to show that the right-hand side of \eqref{dom8} is at least
\[
 \gamma\sqrt{1+t}+\eps\frac{1+B}{(1+t)^{3/2}}.
\]
Both expressions are affine in $B$, so it suffices to consider $B=0$ and $B=t^2$. The two polynomials on the left are then
\[
 P_0(t)=1+t/4+2ct^2-6dt^3,\qquad
 P_1(t)=1+t/4+ct^2-dt^3.
\]
Both have derivative at most $1/4+4c<29/100$ on $[0,1]$. On the right the functions are
\[
 R_0(t)=\gamma\sqrt{1+t}+\frac{\eps}{(1+t)^{3/2}},\qquad
 R_1(t)=\gamma\sqrt{1+t}+\eps\frac{1+t^2}{(1+t)^{3/2}}.
\]
Their derivatives are bounded below by $\gamma/(2\sqrt2)-3\eps>29/100$, using \eqref{eps-bounds}, $\gamma>31/35$ and $\sqrt2<10/7$. Hence $P_j-R_j$ is strictly decreasing on $[0,1]$. At $t=1$,
\[
 P_1(1)=f_8=R_1(1),\qquad
 P_0(1)=\frac54+2e-4d>R_0(1)=\frac{f_8+\sqrt2\gamma}{2},
\]
where the latter follows at once from \eqref{f8lower} and \eqref{eps-bounds}. This proves \eqref{stability} also in the dominant case, strictly if $\rho>1/\sqrt2$.

For equality in \eqref{stability}, the strictness of \eqref{scalar} for $s>2$ and of the dominant comparison for $\rho>1/\sqrt2$ show that the only possible vector has exactly two nonzero coordinates of equal modulus. Write $\eta_i=a_i\xi_i/|a_i|$, $\eta_j=a_j\xi_j/|a_j|$ for these coordinates. Equality then means $\E|\eta_i+\eta_j|=f_8$. Conditioning on $\eta_j$ in Lemma~\ref{octogono}, the equality criterion with $r=1$ (and $-1\in\Omega_8$) shows that $\eta_i$ is uniform on $\eta_j\Omega_8$ for almost every value of $\eta_j$. Independence implies that these rotated octagons coincide for almost every $\eta_j$, so both variables are supported on the same octagon, and the moment conditions force the uniform laws there. Conversely, such a pair attains equality by \eqref{cot}. This establishes sharpness and the equality assertion of Theorem~\ref{stab}. For $m\ge8$, \eqref{clt} and the positive remainder give the optimality of $\gamma$ and nonattainment in finite dimensions for Theorem~\ref{main}.\hfill$\square$

\subsection{Proof of Theorem~\ref{effdim}}
We first obtain an effective comparison of the Fourier integral at large exponents. Recall the notation in Section~\ref{exterior}.
\begin{prop}\label{effectivescalar}
For every law satisfying \eqref{mom} and every real $s\ge2$,
\begin{equation}\label{effectiveF}
 F(s)\ge\gamma\left(1+\frac1{16s}-\frac{67}{500s^{3/2}}-\frac{15}{512s^2}\right).
\end{equation}
Moreover, uniformly over these laws,
\begin{equation}\label{Fasym}
 F(s)=\gamma\left(1+\frac1{16s}+O(s^{-3/2})\right).
\end{equation}
\end{prop}
\begin{proof}
Let $P(y)=1-y+y^2/4-y^3/36+y^4/560$. By \eqref{taylor}, $|K(r,\theta)|\le P(y)$ for $y=r^2/4\in[0,4/3]$. On this interval,
\[
 P'(y)+(1+y/2)P(y)
 =y^2\left(-\frac13+\frac{263y}{2520}-\frac{61y^2}{5040}+\frac{y^3}{1120}\right)\le0.
\]
Indeed, the expression in parentheses is at most $-1/3+263(4/3)/2520+(4/3)^3/1120<0$. Since $P(0)=1$, integration gives
\begin{equation}\label{expK}
 |K(r,\theta)|\le \exp(-r^2/4-r^4/64)\qquad(0\le r\le R).
\end{equation}
For even integers $k\ge2$, iteration of \eqref{rec} gives $T_k\le3T_2/(k+1)$. If $s=k+2u$, $0\le u\le1$, convexity in the exponent gives
\[
 T_s\le (1-u)T_k+uT_{k+2}
 \le3T_2\frac{k+3-2u}{(k+1)(k+3)}\le\frac{3T_2}{s}.
\]
The last inequality follows from $6u-4u^2\le9/4<k+3$. Consequently
$T_s\le 3T_2/s< (67/500)\gamma/s$, by $T_2<79/2000$ and $\gamma>31/35$.

Changing variables $t=\sqrt{s}r$ and using \eqref{expK} on $[0,R]$, we have
\begin{align*}
 F(s)&\ge\int_0^\infty
 \frac{1-\exp(-t^2/4-t^4/(64s))}{t^2}\,\dd t-\frac{T_s}{\sqrt{s}}\\
 &\ge\gamma+\frac{1}{64s}\int_0^\infty t^2e^{-t^2/4}\dd t
 -\frac{1}{8192s^2}\int_0^\infty t^6e^{-t^2/4}\dd t
 -\frac{T_s}{\sqrt{s}}.
\end{align*}
In the first inequality the tail of the comparison exponential is nonnegative; in the second we use $1-e^{-v}\ge v-v^2/2$ for $v\ge0$. The two integrals are $2\sqrt\pi$ and $120\sqrt\pi$. This proves \eqref{effectiveF}.

To obtain \eqref{Fasym}, note that the Taylor estimates also give
$\log|K(r,\theta)|=-r^2/4-r^4/64+O(r^6)$, uniformly for $r$ in a fixed sufficiently small interval $[0,r_0]$. Together with \eqref{expK}, this shows
\[
 0\le e^{-t^2/4-t^4/(64s)}-|K(t/\sqrt{s},\theta)|^s
 \le C e^{-t^2/4}t^6/s^2
 \quad (t\le r_0\sqrt{s})
\]
for an absolute $C$: apply $1-e^{-v}\le v$ to the nonnegative difference of the negative logarithms. On $[r_0,R]$ the same difference of the exponentials is bounded above by $e^{-sr_0^2/4}$, and on $[R,\infty)$ its integral with weight $r^{-2}$ is bounded in absolute value by $T_s+\int_R^\infty e^{-sr^2/4}r^{-2}\dd r$. The estimate on the scaled interval $0\le t\le r_0\sqrt{s}$ gives an integrated error $O(s^{-2})$ against $t^{-2}\dd t$. After division by $\sqrt{s}$ the unscaled tail error is $O(s^{-3/2})$, and the error from $[r_0,R]$ is exponentially small. The preceding Gaussian integrals and $0\le v-(1-e^{-v})\le v^2/2$ now yield \eqref{Fasym}.
\end{proof}

\sub{The squared coefficients}
Normalize $\|a\|_2=1$ and put $p_j=|a_j|^2$. Write
\[
 h(p)=\frac{p^2}{16}-\frac{67p^{5/2}}{500}-\frac{15p^3}{512},
 \qquad H(p)=\max\{\alpha p^2,h(p)\},\qquad p\ge0.
\]
By \eqref{f8lower} and \eqref{eps-bounds},
$\alpha=2(f_8/(\sqrt2\gamma)-1)>7/1250$. If $\max_jp_j\le1/2$, the weighted reduction \eqref{weights} with $q_j=p_j$ on the support of $a$, the scalar bound \eqref{scalar}, and Proposition~\ref{effectivescalar} give
\begin{equation}\label{Hsum}
 \gamma^{-1}\E\left|\sum_j a_j\xi_j\right|\ge1+\sum_j H(p_j).
\end{equation}
We include the zero coordinates, with $H(0)=0$.

For $0<q\le q_0=1/104$ define the tangent
\[
 L_q(p)=h(q)+h'(q)(p-q).
\]
We claim that $H(p)\ge L_q(p)$ for every $p\ge0$. Indeed,
\[
 h''(p)=\frac18-\frac{15}{4}\frac{67}{500}\sqrt p-\frac{90}{512}p
\]
is strictly decreasing, and $h''(1/25)=559/32000>0$. On $[0,1/25]$ the tangent inequality holds by convexity. For $p\ge1/25$ it suffices to prove it at $q=q_0$, since $\partial_q L_q(p)=(p-q)h''(q)\ge0$ for $0<q\le q_0$.

Put $z=153/1000$, $D=h'(q_0)$ and $J=h(q_0)-q_0D$. The elementary bounds $98/1000<\sqrt{q_0}<981/10000$ give
\[
 \frac{877}{10^6}<D<\frac{879}{10^6},\qquad
 -\frac{391}{10^8}<J<-\frac{390}{10^8}.
\]
Since $\sqrt z<3912/10000$, direct substitution gives
\[
 h(z)>z^2\left(\frac1{16}-\frac{67}{500}\frac{3912}{10000}-\frac{15z}{512}\right)
 >\frac{879z}{10^6}-\frac{390}{10^8}>L_{q_0}(z).
\]
Similarly $(7/1250)z^2>(879/10^6)z-390/10^8$. The function $h-L_{q_0}$ is nonnegative on $[0,1/25]$, with nonnegative derivative at $1/25$. Its second derivative decreases and hence can change sign at most once, from positive to negative. Its minimum on $[1/25,z]$ is therefore at an endpoint. This proves $h\ge L_{q_0}$ up to $z$. For $p\ge z$, the function $(7/1250)p^2-L_{q_0}(p)$ is positive at $z$ and has positive derivative, since $2(7/1250)z>879/10^6$. This proves the claim.

For $n\ge104$ use $q=1/n$ in \eqref{Hsum}. As $\sum_jp_j=1$,
\[
 \sum_j H(p_j)\ge\sum_j L_{1/n}(p_j)
 =nh(1/n)=\frac1{16n}-\frac{67}{500n^{3/2}}-\frac{15}{512n^2}.
\]
For $n<104$, the fixed tangent gives $\sum_jH(p_j)\ge D+nJ>877/10^6-391n/10^8$. Theorem~\ref{stab} also gives the bound $\sum_jp_j^2\alpha\ge\alpha/n$ for the normalized deficit. If some $p_j>1/2$, Theorem~\ref{stab} gives a deficit greater than $\alpha/4>7/5000$, which exceeds $D+nJ$ for all $n$, and $1/(16n)$ for $n\ge104$. The bound $\alpha/n$ still holds for all $n$. Thus \eqref{effbound} follows in every case.

Finally, take independent continuous Steinhaus variables and $a_j=n^{-1/2}$. Their radial characteristic function is the real function $\varphi(r)$ of Section~\ref{four}. The radial integral for this sum equals $F(n)$ when $n$ is even. For odd $n\ge3$ the difference is nonnegative and at most $2T_n/\sqrt n$: the characteristic function $\varphi$ is positive on $[0,R]$ by the lower Taylor bound there. By \eqref{Fasym} and the bound for $T_n$, this example has expectation $\gamma(1+1/(16n)+O(n^{-3/2}))$. In conjunction with \eqref{effbound}, it proves \eqref{effasym}, completing Theorem~\ref{effdim}.

\section{A truncated inequality for continuous Steinhaus variables}\label{truncated}
In this section the variables $\zeta_j$ are independent and uniform on the unit circle. We use
\[
 g_0(u)=e^{-u^2/4},\qquad P_s(u)=|J_0(u/\sqrt{s})|^s,\qquad
 B(s)=\int_0^\infty\frac{1-P_s(u)}{u^2}\dd u\quad(s\ge2),
\]
where $J_0=\varphi$ is the Bessel function of order zero. Thus $B(s)=F(s)$ for the continuous law. In this section $T_s$ refers to that law and $R=4/\sqrt3$, as in Section~\ref{exterior}.

\sub{Bounds for the Fourier kernel}
Set $J_1=-J_0'$ and
\[
 k(x)=\int_0^x vJ_1(v)\dd v=\int_0^x J_0(v)\dd v-xJ_0(x).
\]
The series for $J_0$ and $J_1$ give
\begin{equation}\label{ktrunc}
 0\le k(x)\le x^3/6-x^5/80+x^7/2688\le2\quad(0\le x\le2.7),
 \qquad k(x)\le1\quad(0\le x\le1.8).
\end{equation}
Indeed, $J_1(v)\ge v/2-v^3/16>0$ on $(0,2.7]$, and the upper polynomial for $k$ is increasing there and is less than two at $2.7$ and less than one at $1.8$. The same series gives $k(x)\ge x^3/6-x^5/80$ on $[0,2.7]$. The integral representation of $2J_1(v)/v$ as the Fourier transform of the uniform law on the unit disk gives $|k(x)|\le x^3/6$ for all $x\ge0$.

For $x\ge2$ put $v(x)=\sqrt{x}J_0(x)$. The Bessel equation gives
\[
 v''+(1+1/(4x^2))v=0,
 \qquad
 \frac{\dd}{\dd x}\big(v'^2+(1+1/(4x^2))v^2\big)=-\frac{v^2}{2x^3}.
\]
The alternating series give $0.223<J_0(2)<0.224$, $0.576<J_1(2)<0.577$. Hence the energy at two is at most
$2(0.577-0.223/4)^2+(17/16)2(0.224)^2<0.81^2$. In particular
\begin{equation}\label{Jtailtrunc}
 |J_0(x)|\le 0.81/\sqrt{x},\qquad |J_0(x)|\le1/2\quad(x\ge2).
\end{equation}
For the second bound, the first suffices for $x\ge8/3$. On $[2,8/3]$ put $y=x^2/4\in[1,16/9]$. The Taylor bounds give $1-y+y^2/4-y^3/36\le J_0(x)\le1-y+y^2/4$; the upper polynomial is at most $1/4$ and the lower polynomial is at least its value at $16/9$, which exceeds $-1/2$.

Integrating $J_1'=J_0-J_1/x$ by parts gives
\[
 \int_x^\infty J_0(u)\dd u=-J_1(x)+\frac{J_0(x)}x
                  -\int_x^\infty\frac{J_0(u)}{u^2}\dd u .
\]
This also proves convergence of the improper integral. Its value at zero is one, by the Laplace transform $(1+\lambda^2)^{-1/2}$ of $J_0$ and Abel's theorem (the transform follows by angular averaging). Now
$xJ_0(x)-J_1(x)=(\sqrt{x}-1/(2x^{3/2}))v(x)+v'(x)/\sqrt{x}$.
By the energy estimate and Cauchy--Schwarz,
\begin{align}
 |1-k(x)|&\le 0.81\left(\sqrt{x+1/(4x^3)}+\frac{5}{3x^{3/2}}\right)\notag\\
 &\le 0.81\left(\sqrt{x}+\frac{1.7}{x^{3/2}}\right)\qquad(x\ge2.7).\label{ktailtrunc}
\end{align}
The last expression is increasing for $x\ge2.7$.

We also need a comparison at the origin. For $0\le x\le2$, $J_0(x)>0$ and $J_0(x)\le e^{-x^2/4}$: the latter follows from $(e^{x^2/4}J_0(x))'=-e^{x^2/4}xJ_2(x)/2\le0$, with $J_2\ge0$ there by its series. Taylor's inequalities give
$0\le e^{-x^2/4}-J_0(x)\le x^4/32$. Raising to the power $s$ yields
\begin{equation}\label{localtrunc}
 0\le g_0(u)-P_s(u)\le\frac{e}{32s}u^4g_0(u)\qquad(0\le u\le2\sqrt{s}).
\end{equation}

\sub{Scalar estimates}
For the continuous law the integral $T_s$ in Section~\ref{exterior} is radial, and $I(2)=4/\pi$. Hence, by \eqref{refinedL2} and $\pi<355/113$,
\[
 T_2=L_2(R)-\frac4\pi<\frac{129633}{10^5}-\frac{452}{355}
 <\frac{231}{10^4}.
\]
Since $R=4/\sqrt3>2$, \eqref{Jtailtrunc} gives $T_s\le2^{2-s}T_2$. The central comparison \eqref{betagain} and the nonnegativity of $G(s)$ in Section~\ref{integrlevels} therefore imply
\begin{equation}\label{continuousgain}
 s(B(s)-\gamma)>\frac{\gamma}{16}-\sqrt{s}\,2^{2-s}\frac{231}{10^4}.
\end{equation}
The factor $\sqrt{s}\,2^{2-s}$ is decreasing for $s\ge2$, as its logarithmic derivative is $1/(2s)-\log2<0$. Using $\gamma/16>553/10^4$, we obtain
\begin{equation}\label{Btruncbounds}
 \begin{aligned}
 B(s)-\gamma&>0.011 &&(2\le s\le3),\\
 s(B(s)-\gamma)&>0.035 &&(s\ge3),\\
 s(B(s)-\gamma)&>0.0547 &&(s\ge9).
 \end{aligned}
\end{equation}
Indeed, $f(s)=\sqrt{s}\,2^{2-s}$ is convex on $[2,\infty)$, since
$f''(s)/f(s)=(\log2-1/(2s))^2-1/(2s^2)>0$ by $\log2>2/3$. Thus
$553/10^4-(231/10^4)f(s)-11s/1000$ is concave, and its values at two and three are positive (use $\sqrt2<283/200$ and $\sqrt3/2<87/100$). The other two bounds follow from evaluating $f$ at three and nine.

\sub{The non-dominant case}
Normalize $\sum_j|a_j|^2=1$, omit zero coefficients and put $p_j=|a_j|^2$, $Q=\sum_jp_j^2$, $S=\sum_j a_j\zeta_j$. The radial characteristic function is $\phi(u)=\prod_j J_0(u\sqrt{p_j})$. Radial Fourier inversion of $(t-|z|)_+$ gives
\[
 \E(t-|S|)_+=\int_0^\infty \frac{k(tu)}{u^2}\phi(u)\dd u .
\]
Indeed its radial Hankel transform is $\int_0^t(t-r)rJ_0(ur)\dd r=k(tu)/u^3$, by integration by parts. The inversion is absolutely convergent, by \eqref{ktrunc} and \eqref{ktailtrunc}. Using \eqref{fourier}, we obtain
\[
 \E\max\{t,|S|\}=\int_0^\infty\frac{1+(k(tu)-1)\phi(u)}{u^2}\dd u.
\]
Suppose $p_j\le1/2$. Since $|\phi(u)|\le\sum_jp_j P_{1/p_j}(u)$, weighted arithmetic--geometric mean gives
\begin{equation}\label{truncatedweighted}
 \E\max\{t,|S|\}-\gamma-\Psi(t)\ge\sum_jp_j\Delta_{1/p_j}(t),
\end{equation}
where
\[
 \Delta_s(t)=B(s)-\gamma-\Psi(t)+
 \int_0^\infty\frac{1-|1-k(tu)|}{u^2}P_s(u)\dd u .
\]
Throughout let $0\le t\le\tau=3/10$. By \eqref{ktrunc}, the negative part of the integrand is supported on $u\ge9$. From \eqref{ktailtrunc}, since $1.377/(2.7)^{3/2}<1/3$, we have
\[
 (|1-k(tu)|-1)_+\le 0.81\sqrt{\tau u}-2/3\qquad(u\ge9).
\]
This also holds when $tu<2.7$, because the left side is then zero. For $2\le s\le9$, denote the absolute integral of the negative part by $E_s$. Applying \eqref{Jtailtrunc} gives
\[
 E_s\le\int_9^\infty (0.81\sqrt{\tau u}-2/3)\,
                   0.81^s s^{s/4}u^{-2-s/2}\dd u .
\]
The factor $0.81^s s^{s/4}u^{-s/2}$ decreases in $s$ on $[2,9]$, $u\ge9$, and its product with $s$ decreases on $[3,9]$. Indeed, their logarithmic derivatives are $\log(0.81)+(1+\log s)/4-\tfrac12\log u$ and this quantity plus $1/s$, respectively; both are negative on the stated intervals (use $\log9>2$ and $\log(0.81)<-0.19$). Consequently, using $\sqrt\tau<11/20$, $\sqrt2<10/7$, $3^{3/4}<7/3$, $0.81^2<2/3$ and $0.81^4<11/25$,
\begin{align*}
 E_s&\le 0.81^2\sqrt2\left(\frac{\sqrt\tau}{50}-\frac1{243}\right)
       <0.0067 &&(2\le s\le3),\\
 sE_s&\le \frac{3\cdot0.81^4 3^{3/4}\sqrt\tau}{162}
       <0.011 &&(3\le s\le9).
\end{align*}

On $[0,2\sqrt{s}]$ we have $0\le k(tu)\le1$ and $P_s(u)\ge(1-u^2/(4s))^s$. Thus the positive part of the integral is at least
\[
 \int_0^{2\sqrt{s}}(t^3u/6-t^5u^3/80)(1-u^2/(4s))^s\dd u
 =\frac{t^3s}{3(s+1)}-\frac{t^5s^2}{10(s+1)(s+2)}.
\]
Since $\Psi(t)\le t^3/3-t^5/10+t^7/42$ and $s^2/((s+1)(s+2))\le1$, we conclude that
\[
 \Delta_s(t)\ge B(s)-\gamma-\frac{t^3}{3(s+1)}-\frac{t^7}{42}-E_s.
\]
Substituting \eqref{Btruncbounds}, we get $\Delta_s(t)>0.0008/s$ for $2\le s\le9$. For example, on $[2,3]$ the right side exceeds
$0.011-0.003-0.3^7/42-0.0067>0.0004$, and on $[3,9]$ multiply by $s$ and use $0.035-0.009-9\cdot0.3^7/42-0.011>0.0008$.

For $s\ge9$ compare the integral on $[0,6]$ with its Gaussian counterpart. By \eqref{localtrunc} and $|k(tu)|\le t^3u^3/6$,
\[
 \int_0^6\frac{k(tu)}{u^2}(g_0(u)-P_s(u))\dd u
 \le\frac{et^3}{192s}\int_0^\infty u^5g_0(u)\dd u=\frac{et^3}{3s}.
\]
The omitted Gaussian integral has absolute value at most $(t^3/3)e^{-9}$. The negative part on $[9,\infty)$ is bounded by
\[
 \int_9^\infty0.81\sqrt{\tau u}\,u^{-2}(g_0(u)+2^{-s})\dd u
 \le (e^{-81/4}+2^{-s})\frac{1.62\sqrt{\tau}}3.
\]
Indeed $P_s(u)\le g_0(u)$ for $u\le2\sqrt{s}$ and $P_s(u)\le2^{-s}$ thereafter. Since $s2^{-s}$ decreases for $s\ge9$, these estimates and \eqref{Btruncbounds} yield
\[
 \Delta_s(t)\ge\frac{0.0547-e\tau^3/3-0.006}{s}-2\cdot10^{-6}
 >\frac{0.0008}{s}-2\cdot10^{-6}.
\]
Here $e<2.719$, $e^9>8000$ and $e^{81/4}>e^{18}>8000^2$. It follows from \eqref{truncatedweighted} that, if $1/9\le\max_jp_j\le1/2$,
\begin{equation}\label{mixedtrunc}
 \E\max\{t,|S|\}\ge\gamma+\Psi(t)+0.0008Q-2\cdot10^{-6}
 \ge\gamma+\Psi(t)+Q/10^4 ,
\end{equation}
since $Q\ge1/81$.

\sub{Small coefficients}
Suppose $p_*:=\max_jp_j\le1/9$. For $u\le2/\sqrt{p_*}$, telescoping the product and using the estimate for $e^{-x^2/4}-J_0(x)$ above gives
\[
 |\phi(u)-g_0(u)|\le(e/32)Qu^4g_0(u).
\]
For $s\ge9$ we have, using \eqref{Jtailtrunc} on $[2,4]$ and $|J_0(x)|\le x^{-1/2}$ beyond four,
\[
 \int_{2\sqrt{s}}^\infty uP_s(u)\dd u
 \le s2^{-s}\left(6+\frac{16}{s/2-2}\right)\le\frac{1.97}{s}.
\]
The last comparison follows because $s^2 2^{-s}$ decreases for $s\ge9$. Beyond $2/\sqrt{p_*}$, use $|\phi|\le\sum_j p_jP_{1/p_j}$ and bound each $P_{1/p_j}$ by $g_0$ before $2/\sqrt{p_j}$, using the preceding integral estimate thereafter. We obtain
\[
 \int_0^\infty u|\phi(u)-g_0(u)|\dd u
 \le 2eQ+4e^{-1/p_*}+1.97Q<7.5Q.
\]
For the strict inequality use $Q\ge p_*^2$ and $4e^{-1/p_*}/p_*^2\le324e^{-9}$. The characteristic functions are integrable on $\R^2$, so inversion gives $2\pi\|f_S-f_G\|_\infty\le7.5Q$, with $f_G(z)=\pi^{-1}e^{-|z|^2}$. Since $\int_{\C}(t-|z|)_+\dd z=\pi t^3/3$, the difference of the truncation gains is at most $7.5 t^3Q/6$. The ordinary weighted reduction and \eqref{Btruncbounds} give $\E|S|\ge\gamma+0.0547Q$. Therefore
\begin{equation}\label{diffusetrunc}
 \E\max\{t,|S|\}\ge\gamma+\Psi(t)+(0.0547-7.5t^3/6)Q
 \ge\gamma+\Psi(t)+Q/10^4.
\end{equation}

\sub{A dominant coefficient}
Let $h(r)=\E|1+r\zeta|$ for a continuous Steinhaus variable $\zeta$. We shall use the elementary bound
\begin{equation}\label{dominantpoly}
 h(r)\ge1+r^2/4+r^4/64+r^6/256-r^8/625\qquad(r\ge0).
\end{equation}
For $r\le1$ this is immediate from the nonnegative binomial series. For $r\ge1$ use the terms through degree eight of $h(1/r)$ and $h(r)=rh(1/r)$. After multiplication by $r^7$ the difference is bounded below by the polynomial
\[
 P(r)=r^{15}/625-r^{13}/256-r^{11}/64-r^9/4+r^8-r^7
          +r^6/4+r^4/64+r^2/256+25/16384.
\]
For $w\ge0$, the binomial theorem gives
\begin{align*}
 P(1+w)&\ge \tfrac45w^2+\tfrac{25}{12}w^3+\tfrac32w^4
 -\tfrac52w^5-\tfrac{17}{3}w^6-\tfrac{18}{5}w^7
 +\tfrac75w^8+4w^9+\tfrac72w^{10}.
\end{align*}
By the arithmetic--geometric mean inequality,
\begin{align*}
 \tfrac45w^2+\tfrac75w^8&\ge\tfrac{21}{10}w^5,&
 \tfrac{25}{12}w^3+4w^9&\ge\tfrac{173}{30}w^6,\\
 w^4+\tfrac72w^{10}&\ge\tfrac{18}{5}w^7,&
 \tfrac12w^4+\tfrac1{10}w^6&\ge\tfrac25w^5.
\end{align*}
Adding these inequalities proves $P(1+w)\ge0$, and hence \eqref{dominantpoly}.

If $\max_jp_j\ge1/2$, factor out a coefficient of largest modulus and write the remaining sum as $X=\sum_j b_j\zeta_j$, where $q=\sum_j|b_j|^2\le1$. Then $\E|S|=\E h(|X|)/\sqrt{1+q}$. Put $Q_k=\sum_j|b_j|^{2k}$. The multinomial formula
$\E|X|^{2k}=(k!)^2\sum_{|\nu|=k}\prod_j |b_j|^{2\nu_j}/(\nu_j!)^2$ gives
\begin{align*}
 \E|X|^4&=2q^2-Q_2,\\
 \E|X|^6&=6q^3-9qQ_2+4Q_3,\\
 \E|X|^8&=24q^4-72q^2Q_2+18Q_2^2+64qQ_3-33Q_4.
\end{align*}
Set $c=1/256$, $d=1/625$ and $A(q)=1+q/4+q^2/32+6cq^3-24dq^4$. From \eqref{dominantpoly}, $Q_2\le q^2$ and $Q_3^2\le Q_2Q_4$, completing the square gives
\begin{align*}
 \E h(|X|)&\ge A(q)+Q_2 U(q),\\
 U(q)&=-1/64-9cq+54dq^2-(64dq-4c)^2/(132d).
\end{align*}
This is also valid for $Q_2=0$, in which case $q=0$. Thus $\E h(|X|)\ge\min\{A(q),A(q)+q^2U(q)\}$. The two polynomials in this minimum are
\begin{align*}
 A(q)&=1+q/4+q^2/32+3q^3/128-24q^4/625,\\
 A(q)+q^2U(q)&=1+q/4+7823q^2/540672+29q^3/8448-34q^4/20625.
\end{align*}
For either polynomial $A_0$, $2(1+q)A_0'(q)-A_0(q)<0$ on $[0,1]$. For the first this follows by splitting at $4/5$: its derivative numerator is
$-1/2+3q/8+15q^2/64-15201q^3/80000-168q^4/625$.
For the second the sum of its positive nonconstant coefficients in the derivative numerator is less than $0.38$, whereas the constant is $-1/2$. Both quotients by $\sqrt{1+q}$ are therefore decreasing. Substitution at one gives
\[
 \E|S|\ge\frac{\min\{A(1),A(1)+U(1)\}}{\sqrt2}>0.89537.
\]
Since $\Psi(t)\le 0.009$, $\gamma<0.886227$ and $Q\le1$, this proves
$\E\max\{t,|S|\}>\gamma+\Psi(t)+Q/10^4$ in the dominant case.

\sub{Proof of Theorem~\ref{truncthm}}
The three cases above prove the asserted inequality for normalized coefficients, and homogeneity gives the general form. Equal coefficients $a_j=n^{-1/2}$ give the limiting value $\gamma+\Psi(t)$ by the central limit theorem and uniform integrability of the moduli, as in \eqref{clt}. More generally if $\max_j|a_j|\to0$ in a sequence of normalized vectors, the Lindeberg central limit theorem applies to the corresponding triangular array (all summands are bounded by the largest coefficient). Conversely, \eqref{truncstable} implies that any minimizing sequence satisfies $\sum_j|a_j|^4\to0$, hence $\max_j|a_j|\to0$. In particular the Gaussian value is never attained by a nonzero finite vector.

\section{Consequences and applications}\label{aplic}
\subsection{Optimality of the moment hypothesis}
\begin{cor}\label{momentoptimal}
The number seven in the moment hypothesis \eqref{mom} is optimal for the universal Gaussian lower bound: the vanishing of the first six complex moments does not suffice to ensure
\[
 \E\left|\sum_j a_j\xi_j\right|\ge\gamma\|a\|_2
\]
for all independent unimodular variables and all coefficient vectors.
\end{cor}
\begin{proof}
Take independent variables uniformly distributed on the seventh roots of unity. Their first six complex moments vanish, whereas for $a=(1,-1)/\sqrt2$ formula \eqref{cot} gives
\[
 \E\left|\frac{\xi_1-\xi_2}{\sqrt2}\right|
 =\kappa_7<\gamma.
\]
The converse sufficiency follows from Theorem~\ref{stab}. Thus seven is the smallest integer for which vanishing of all moments up to that order implies the stated universal bound.
\end{proof}

\subsection{Minimizing sequences and finite dimensions}
\begin{cor}\label{minseq}
Fix $m\ge8$ and a sequence $a^{(k)}\in\C^{n_k}$ with $\|a^{(k)}\|_2=1$. Then
\[
 M_m(a^{(k)})\longrightarrow\gamma
 \quad\Longleftrightarrow\quad
 \|a^{(k)}\|_\infty\longrightarrow0 .
\]
In dimension $n$, the ratio in \eqref{def} is at least $\gamma+\eps/n$.
\end{cor}
\begin{proof}
The forward implication follows from \eqref{stability} and $\|a\|_\infty^4\le\sum_j |a_j|^4$. Conversely, if the largest modulus tends to zero, the Lindeberg condition holds because the modulus of each summand is $|a_j^{(k)}|$. The total covariance matrix in each row is $\tfrac12\mathrm{Id}_2$. Applying the Lindeberg theorem to every real projection and then the Cram\'er--Wold criterion, the sums converge in distribution to $G$ as in \eqref{clt}. Their moduli are uniformly integrable, since their second moments are one, so their expectations converge as well. Finally, Cauchy--Schwarz gives $1=(\sum_j |a_j|^2)^2\le n\sum_j |a_j|^4$.
\end{proof}
The same proof applies to triangular arrays satisfying \eqref{mom}, with independence within each row. In particular, the stability estimate applies to variables uniform on the circle. For $2\le m\le7$, by contrast, the best constant is attained in dimension two. When $m\in\{3,5,7\}$, $(1,-1)$ is an extremizer but $(1,1)$ is not.

\subsection{Minimizing sequences in the cotangent regime}
For real coefficients in the Rademacher case, De, Diakonikolas and Servedio \cite{dds} proved a quantitative stability inequality. For $2\le m\le7$ and $n\ge2$, define the set of normalized complex extremizers by
\[
 \mathcal E_{m,n}=\bigcup_{1\le i<j\le n}
 \left\{b\in\C^n:\|b\|_2=1,\ 
 \operatorname{supp}(b)=\{i,j\},\ b_j/b_i\in-\Om\right\}.
\]
Distances are taken in the Euclidean norm.
\begin{cor}\label{smallminseq}
Fix $2\le m\le7$ and let $a^{(k)}\in\C^{n_k}$, $n_k\ge2$, with $\|a^{(k)}\|_2=1$. Then
\[
 M_m(a^{(k)})\longrightarrow\kap
 \quad\Longleftrightarrow\quad
 \operatorname{dist}_2(a^{(k)},\mathcal E_{m,n_k})\longrightarrow0.
\]
\end{cor}
\begin{proof}
We use the notation $p_j=|a_j|^2$ and order the coordinates so that $p_1\ge p_2\ge\cdots$; the row index $k$ is suppressed. The reverse implication follows from
\begin{equation}\label{lipM}
 |M_m(a)-M_m(b)|\le M_m(a-b)\le\|a-b\|_2,
\end{equation}
which follows from the reverse triangle inequality and the second-moment identity.

We first record the scalar gap needed for $m=2$, which was not covered by Proposition~\ref{smallscalar}. In this case $K_2(r,\theta)=\cos(r\cos\theta)$, so the change of radial variable and the angular average give
\[
 I_2(s)=\frac2\pi\int_0^\infty\frac{1-|\cos t|^s}{t^2}\dd t
       =\frac2\pi\int_0^{\pi/2}\frac{1-\cos^s t}{\sin^2 t}\dd t.
\]
The second equality follows by evenness and $\pi$-periodicity of the numerator, splitting the real line into translates of $[-\pi/2,\pi/2]$ and using the classical partial fraction identity $\sum_{k\in\mathbb Z}(t+k\pi)^{-2}=1/\sin^2t$.
Integration by parts (both boundary terms vanish) yields
\[
 F_2(s)=\frac{2\sqrt s}{\pi}\int_0^{\pi/2}\cos^s t\dd t
       =\frac2\pi\int_0^{\pi\sqrt s/2}\cos^s(u/\sqrt s)\dd u .
\]
For fixed $u>0$ in the interior of the integration interval, the logarithmic derivative of the last integrand with respect to $s$ is
$\log\cos t+(t/2)\tan t$, where $t=u/\sqrt s$.
As a function of $t$, this expression vanishes at zero and has derivative $(t-\sin t\cos t)/(2\cos^2t)>0$ on $(0,\pi/2)$. The integrand increases strictly with $s$ on its common domain, and the integration interval increases as well. Thus $F_2(s)$ is strictly increasing for $s\ge2$ and $F_2(2)=\kappa_2$.

Suppose now that $M_m(a^{(k)})\to\kap$. For $3\le m\le7$, by \eqref{dominant-deficit}, if $p_1>1/2$ then
$M_m(a)-\kap\ge(3d/2)(2p_1-1)/\sqrt{p_1}$, and hence
$(p_1-1/2)_+\to0$. For $m=2$, conditioning on $\xi_1$ and using Jensen's inequality for the independent mean-zero remainder gives $M_2(a)\ge\sqrt{p_1}$, proving the same conclusion. In particular $p_1<1$ eventually. Omit zero coordinates and take the following admissible weights in Lemma~\ref{pond}:
\[
 q_j=p_j\quad(p_1\le1/2);\qquad
 q_1=\tfrac12,\quad q_j=\frac{p_j}{2(1-p_1)}\quad(j>1,\ p_1>1/2).
\]
For both choices $0<q_j\le1/2$, $\sum_j q_j=1$ and
$\sum_j|p_j-q_j|\to0$. Also $c_j=\sqrt{p_j/q_j}$ converges to $1$ uniformly over the nonzero coordinates: in the dominant case its only possible values are $\sqrt{2p_1}$ and $\sqrt{2(1-p_1)}$.
Consequently, using \eqref{weights} together with the scalar inequalities for $m=2$ and $3\le m\le7$,
\[
 0\le\sum_j q_j\big(F_m(1/q_j)-\kap\big)
 \le
 \frac{M_m(a)-\kap\sum_j q_jc_j}{\min_j c_j}
 \longrightarrow0.
\]

For every fixed $0<\delta<1/6$, the scalar gap $F_m(s)-\kap$
is bounded below by some $\eta_{m,\delta}>0$ on
$s\ge(1/2-\delta)^{-1}$. For $m=2$ this follows from strict monotonicity. For $3\le m\le7$, $F_m$ is continuous on compact intervals of $[2,\infty)$ by dominated convergence in the defining integral, Proposition~\ref{smallscalar} gives strict positivity for $s>2$, and \eqref{beta} with $T_s\le T_4$ gives $\liminf_{s\to\infty} F_m(s)\ge\gamma>\kap$. The preceding weighted estimate therefore implies
\[
 \sum_{q_j\le1/2-\delta}q_j\longrightarrow0.
\]
At most two weights can exceed $1/2-\delta$, since $\delta<1/6$. Eventually there must be two such weights because each weight is at most $1/2$ and their sum tends to one. Both weights therefore tend to $1/2$. As $\sum_j|p_j-q_j|\to0$, the two largest $p_j$ tend to $1/2$ and $\sum_{j>2}p_j\to0$.

Retain the phases of these two coordinates, set their moduli to $1/\sqrt2$, and set the others to zero. The resulting vector $b^{(k)}$ satisfies $\|a^{(k)}-b^{(k)}\|_2\to0$. By \eqref{lipM}, $M_m(b^{(k)})\to\kap$. After multiplication by a common unimodular scalar, $b^{(k)}$ is described by the relative phase $\lambda_k\in\mathbb T$. Compactness of $\mathbb T$, continuity, and the equality characterization in Theorem~\ref{main} imply that $\operatorname{dist}(\lambda_k,-\Om)\to0$. Replacing $\lambda_k$ by a closest point in $-\Om$ gives an element of $\mathcal E_{m,n_k}$ at distance tending to zero from $a^{(k)}$.
\end{proof}
\subsection{The multiple Blei--Khintchine inequality}
Let $d$ denote the number of blocks and $m$ the order of the roots of unity. For $1\le k\le d$, let $(\xi_j^{(k)})_{j=1}^{N_k}$ be families of $m$-Steinhaus variables, with all the variables mutually independent. For a finite complex array $a=(a_{j_1,\ldots,j_d})$, with Euclidean norm $\|a\|_2=(\sum_{j_1,\ldots,j_d}|a_{j_1,\ldots,j_d}|^2)^{1/2}$, set
\[
 X_a=\sum_{j_1=1}^{N_1}\cdots\sum_{j_d=1}^{N_d}
 a_{j_1,\ldots,j_d}\xi_{j_1}^{(1)}\cdots\xi_{j_d}^{(d)}.
\]
\begin{cor}\label{tensor}
For every $d\ge1$ and $m\ge2$, the smallest constant independent of the dimensions in $\|a\|_2\le \mathcal B_{d,m,1}\E|X_a|$ is
\begin{equation}\label{mult}
 \mathcal B_{d,m,1}=A_{1,m}^{-d}
 =\begin{cases}
 \left(\dfrac{m}{\sqrt2}\tan\dfrac{\pi}{2m}\right)^d,&2\le m\le7,\\[5pt]
 (2/\sqrt\pi)^d,&m\ge8 .
 \end{cases}
\end{equation}
\end{cor}
\begin{proof}
For $d=1$, this is Theorem~\ref{main} with the convention of \cite[Theorem 2.5]{cnpr}. For $d\ge2$, write $X_a=\sum_i\xi_i^{(1)}Y_i$, where $Y_i$ is the chaos in the remaining $d-1$ blocks associated with the slice $a_{i,\cdot}$. Conditioning on the remaining blocks and using convexity of the Euclidean norm, we obtain
\[
 \E|X_a|\ge A_{1,m}\E\left(\sum_i |Y_i|^2\right)^{1/2}
 \ge A_{1,m}\left(\sum_i(\E|Y_i|)^2\right)^{1/2}
 \ge A_{1,m}^{d}\|a\|_2 ,
\]
by the induction hypothesis. For sharpness, take $a=u^{\otimes d}$ with $\|u\|_2=1$. Then $X_a$ is the product of $d$ independent copies of the linear sum, so $\E|X_a|=M_m(u)^d$. Take an extremizer, or a minimizing sequence, for the linear inequality.
\end{proof}
Formula \eqref{mult} gives the sharp value in \cite[Theorem 4.7]{cnpr} for $p=1$. 

\subsection{Equality and bounds in fixed dimensions}
For $2\le m\le7$, taking $N_1=\cdots=N_d=2$ and
\[
 a_{j_1,\ldots,j_d}=2^{-d/2}(-1)^{\sum_{k=1}^d(j_k-1)}
 \qquad(j_k\in\{1,2\})
\]
gives an array of Euclidean norm one. Indeed,
\[
 X_a=\prod_{k=1}^d\frac{\xi_1^{(k)}-\xi_2^{(k)}}{\sqrt2},
 \qquad \E|X_a|=\kap^d.
\]

For $m\ge8$, applying Theorem~\ref{effdim} at each step of the induction gives the dimension-dependent estimate
\[
 \E|X_a|\ge
 \gamma^d\left[\prod_{k=1}^d(1+d_{N_k})\right]\|a\|_2 .
\]
Thus no nonzero array in fixed finite dimensions attains the constant in \eqref{mult}. For fixed $d$, a normalized sequence of arrays can be minimizing only if its smallest dimension tends to infinity. When $N_k=n$ for every $k$, the choice $a_{j_1,\ldots,j_d}=n^{-d/2}$ gives
\[
 \E|X_a|=\left(\E\left|n^{-1/2}\sum_{j=1}^n \xi_j\right|\right)^d
 \longrightarrow\gamma^d
\]
by \eqref{clt}. 

\subsection{A finite-dimensional consequence for Littlewood's inequality}
Let $N,M$ be positive integers and $A=(a_{ij})\in\C^{N\times M}$. Define the norm of the associated complex bilinear form $T_A:\ell_\infty^N\times\ell_\infty^M\to\C$ by
\[
 \|T_A\|=\sup_{|x_i|\le1,\ |y_j|\le1}
       \left|\sum_{i=1}^N\sum_{j=1}^M a_{ij}x_i y_j\right|.
\]
Write $C_{\C}(N,M)$ for the optimal constant in the finite-dimensional Littlewood $4/3$ inequality
\[
 \left(\sum_{i,j}|a_{ij}|^{4/3}\right)^{3/4}
 \le C_{\C}(N,M)\,\|T_A\|.
\]
\begin{cor}\label{littlewoodfinite}
With $d_n$ as in \eqref{dimdelta},
\[
 C_{\C}(N,M)\le\frac{2}{\sqrt\pi\sqrt{(1+d_N)(1+d_M)}}.
\]
In particular,
\[
 C_{\C}(n,n)\le
 \frac{2}{\sqrt\pi}
 \left(1+\frac1{16n}-\frac{67}{500n^{3/2}}-\frac{15}{512n^2}\right)^{-1}
 \qquad(n\ge104).
\]
\end{cor}
\begin{proof}
Set $r_i=(\sum_j|a_{ij}|^2)^{1/2}$, $c_j=(\sum_i|a_{ij}|^2)^{1/2}$,
$R=\sum_i r_i$ and $C=\sum_j c_j$.
For any fixed $y\in\mathbb T^M$, choosing the phases of $x_i$ to align the row sums gives
$\sum_i|\sum_j a_{ij}y_j|\le\|T_A\|$. Average over independent continuous Steinhaus variables $y_j$, which satisfy \eqref{mom}. By Theorem~\ref{effdim}, $\|T_A\|\ge\gamma(1+d_M)R$.
Interchanging the two variables gives $\|T_A\|\ge\gamma(1+d_N)C$.
For completeness, Blei's mixed-norm interpolation follows by H\"older's inequality with exponents $(3,3,3)$:
\begin{align*}
 \sum_{i,j}|a_{ij}|^{4/3}
 &=\sum_{i,j}
 \left(\frac{|a_{ij}|^2}{r_i}\right)^{1/3}
 \left(\frac{|a_{ij}|^2}{c_j}\right)^{1/3}
 (r_i c_j)^{1/3}\\
 &\le R^{1/3}C^{1/3}(RC)^{1/3}=(RC)^{2/3},
\end{align*}
omitting zero rows and columns. Taking the $3/4$ power and substituting the two bounds proves the assertion.
\end{proof}
The preprint \cite[Theorem 1.2(b)]{eriksson} announces the bound
\[
 C_{\C}(N,M)\le\frac{2}{\sqrt\pi\sqrt{(1+c_*/N)(1+c_*/M)}},
 \qquad c_*=2\left(\frac{4\sqrt2}{\pi^{3/2}}-1\right).
\]
Our bound is smaller whenever $N,M\ge46$. Indeed, $c_*<4/125$ follows by squaring and using $\pi>333/106$. On $46\le n\le104$, the concave quadratic
$n(877/10^6-391n/10^8)$ is greater than $4/125$ at both endpoints and hence throughout the interval. For $n\ge104$,
\[
 nd_n=\frac1{16}-\frac{67}{500\sqrt n}-\frac{15}{512n}
 \ge\frac1{16}-\frac{67}{5000}-\frac{15}{512\cdot104}>\frac4{125}.
\]
The first-order coefficient of this dimension-dependent upper bound in equal dimensions is $1/16$. The sharpness statement in Theorem~\ref{effdim} concerns the scalar dimensional lower constant $D_n$, not the optimal Littlewood constant.

\subsection{An upper bound independent of the dimension}\label{uniflittlewood}
We apply Theorem~\ref{truncthm} to both matrix orientations, using the following selective randomization inequality.

\begin{lema}\label{selector}
Suppose that $\|T_A\|=1$, and put $\ell_i=\sum_j|a_{ij}|$. For every $\alpha\ge1/4$,
\[
 \sum_i\E\max\left\{\left|\sum_j a_{ij}\zeta_j\right|,\alpha\ell_i^2\right\}
 \le K(\alpha):=2\alpha+\frac1{8\alpha}.
\]
\end{lema}
\begin{proof}
For complex $b,d$ and a Steinhaus variable $\zeta$, the binomial series for $h$ gives
$\E|b+d\zeta|\ge(|b|^2+|d|^2/2)^{1/2}$. For $|d|\le|b|$ use $h(r)\ge1+r^2/4$; for $|d|>|b|$ interchange the two moduli. If $d_1,\ldots,d_k\in\C$, condition on the first $k-1$ variables and use the preceding inequality. Jensen's inequality for the increasing convex function $u\mapsto\sqrt{u^2+|d_k|^2/2}$ on $[0,\infty)$ and induction give
\[
 \E\left|b+\sum_{j=1}^k d_j\zeta_j\right|
 \ge\left(|b|^2+\tfrac12\sum_{j=1}^k|d_j|^2\right)^{1/2}.
\]

Fix $y\in\mathbb T^M$ and a subset $I$ of the rows. Choose $x_i^0$ of modulus one for $i\notin I$ so that $x_i^0(Ay)_i=|(Ay)_i|$, and set $b_j=\sum_{i\notin I}x_i^0a_{ij}$. Then $\sum_j|b_j|\ge U:=\sum_{i\notin I}|(Ay)_i|$. Independently randomize the phases $x_i$ for $i\in I$. For each choice of these phases the sum of the moduli of the column sums is at most one. Averaging, applying the preceding estimate in each column and using Minkowski's inequality in $\R^2$ give
\[
 1\ge\sqrt{U^2+V^2/2},\qquad
 V=\sum_j\left(\sum_{i\in I}|a_{ij}|^2\right)^{1/2}.
\]
Another application of Minkowski, to the vectors $(|a_{ij}|)_{i\in I}$ as $j$ varies, gives $V^2\ge\sum_{i\in I}\ell_i^2$. Hence
\[
 U+\alpha\sum_{i\in I}\ell_i^2
 \le U+2\alpha(1-U^2)\le2\alpha+\frac1{8\alpha}.
\]
Choose $I=\{i: |(Ay)_i|<\alpha\ell_i^2\}$ and integrate with respect to $y$.
\end{proof}

\Needspace{8\baselineskip}
\begin{prop}\label{varlittlewood}
Normalize $\|T_A\|=1$ and put $L=\sqrt{RC}$, where $R,C$ are as in the proof of Corollary~\ref{littlewoodfinite}. Let $Z=(\sum_{i,j}|a_{ij}|^{4/3})^{3/4}$ and
\[
 D=3\big(1-(Z/L)^{4/3}\big).
\]
Define $\chi:[0,\infty)\to[0,1]$ as the inverse on $[0,2]$ of the decreasing function $F_0(x)=2+x^2-3x^{2/3}$, $0\le x\le1$, and set $\chi(d)=0$ for $d\ge2$. Then for $1/4\le\alpha\le\pi/12$,
\begin{equation}\label{relaxlittlewood}
 L\left[\gamma+\Psi(\alpha L\chi(D)^2)\right]\le K(\alpha).
\end{equation}
\end{prop}
\begin{proof}
Omit zero rows and columns. The three arrays in the normalized H\"older inequality are
\[
 P_{ij}=\frac{|a_{ij}|^2}{Rr_i},\qquad
 Q_{ij}=\frac{|a_{ij}|^2}{Cc_j},\qquad
 U_{ij}=\frac{r_i c_j}{RC}.
\]
All have sum one, and
$D=\sum_{ij}(P_{ij}+Q_{ij}+U_{ij}-3(P_{ij}Q_{ij}U_{ij})^{1/3})$.
Put $w_i=r_i/R$ and denote the sum of the cell deficits in row $i$, divided by $w_i$, by $d_i$. Then $\sum_i w_id_i=D$. With $x_i=\sqrt{R}\ell_i/(C\sqrt{r_i})$, Cauchy--Schwarz gives
$\sum_j Q_{ij}/w_i\ge x_i^2$; also $\sum_jP_{ij}=\sum_jU_{ij}=w_i$.
The inequality $\sum_j |a_{ij}|^{4/3}\le \ell_i^{2/3}r_i^{2/3}$ gives
$\sum_j(P_{ij}Q_{ij}U_{ij})^{1/3}/w_i\le x_i^{2/3}$. Consequently
\[
 d_i\ge2+x_i^2-3x_i^{2/3},\qquad x_i\ge\chi(d_i).
\]
The last implication follows from monotonicity on $[0,1]$; it is immediate for $x_i\ge1$ or $d_i\ge2$. The function $\chi$ is nonnegative, decreasing and convex: on $(0,1)$, $F_0'<0$ and $F_0''>0$, so the second derivative of its inverse is $-F_0''/(F_0')^3>0$; as $d\uparrow2$, $\chi'(d)\to0$ because $F_0'(x)\to-\infty$ as $x\downarrow0$. Its extension by zero is thus convex.

We have $R,C\le1/\gamma$. Assume first $R\ge C$. In applying Lemma~\ref{selector} and Theorem~\ref{truncthm}, replace the normalized level $\alpha\ell_i^2/r_i=\alpha C^2x_i^2/R$ by the smaller level $\alpha C^2\chi(d_i)^2/R$. Since $C^2/R\le L$ and $\chi(d_i)\le1$, these levels are at most $\alpha L\le\pi/(12\gamma)=\sqrt\pi/6<0.3$. Consequently
\[
 K(\alpha)\ge R\sum_iw_i\left[\gamma+
 \Psi\left(\alpha\frac{C^2}{R}\chi(d_i)^2\right)\right]
 \ge R\left[\gamma+\Psi\left(\alpha\frac{C^2}{R}\chi(D)^2\right)\right].
\]
The second inequality is Jensen's: $\Psi$ is increasing and convex, and the square of the nonnegative convex function $\chi$ is convex.

For fixed $L$ and $D$, the function
$u\mapsto u[\gamma+\Psi(\alpha L^4\chi(D)^2/u^3)]$ is increasing on $[L,1/\gamma]$. Its derivative is $\gamma+\Psi(t)-3t\Psi'(t)\ge\gamma-3t\ge0$, since $t\le\alpha L\le\gamma/3$ and $\Psi'(t)\le1$. Evaluate it at $u=R\ge L$. If $C\ge R$, apply the same argument to the transpose. This proves \eqref{relaxlittlewood}.
\end{proof}

In fact the same proof yields \eqref{relaxlittlewood} with $\gamma$ replaced in its left side by $\gamma+1/(10^4\max\{N,M\})$: for each normalized row the fourth-power sum in Theorem~\ref{truncthm} is at least $1/M$, and for a normalized column it is at least $1/N$. This gives a dimension-dependent strengthening of the relaxation.

The two moment inequalities implicit in Proposition~\ref{varlittlewood} yield a stronger relaxation. For a fixed truncation level $\tau=3/10$ and $\beta>0$, set
\[
 h_\beta(v)=\Psi(\min\{\beta v^3,\tau\}),\qquad
 m_\tau=\Psi(\tau),\qquad c_\beta=(\tau/\beta)^{1/3}.
\]
For $0\le q\le1$, define
\begin{equation}\label{phimom}
 \Phi_\beta(q)=\inf\left\{\int h_\beta(v)\dd\mu(v):
 \int v\dd\mu(v)\ge q,\quad\int v^3\dd\mu(v)\le1\right\},
\end{equation}
where $\mu$ ranges over probability measures on $[0,\infty)$. Set $\Phi_0(q)=0$.

\begin{prop}[The two-moment problem]\label{exactmom}
For $0<q<1$ and $\beta>0$ there are unique $0<r<1<s$, with $r<c_\beta<s$, satisfying
\begin{equation}\label{rseq}
 \frac{m_\tau-h_\beta(r)}{h_\beta'(r)}
   =\frac{(s-r)(2s+r)}{3(s+r)},\qquad
 q=\frac{1+rs(r+s)}{r^2+rs+s^2}.
\end{equation}
Put $p=(1-r^3)/(s^3-r^3)$. Then
\[
 \Phi_\beta(q)=(1-p)h_\beta(r)+p m_\tau .
\]
The unique minimizing measure is $(1-p)\delta_r+p\delta_s$. At $q=0$ and $q=1$ the minimizing measures are $\delta_0$ and $\delta_1$, respectively.
\end{prop}
\begin{proof}
On $[0,c_\beta]$, the function $v\mapsto\Psi(\beta v^3)$ is strictly convex and increasing, with positive derivative in the interior. For each $0<r<c_\beta$ let $s>r$ solve the first equation of \eqref{rseq}. Its right side, denoted by $J(r,s)$, increases continuously from zero to infinity as $s$ increases from $r$ to infinity. Put
\[
 B=\frac{h_\beta'(r)}{3(s^2-r^2)},\qquad
 A=3Bs^2,\qquad D=h_\beta(r)-Ar+Br^3.
\]
The polynomial $P(v)=Av-Bv^3+D$ is concave, is tangent to $h_\beta$ at $r$, and has its maximum at $s$. The first equation of \eqref{rseq} says that $P(s)=m_\tau$. Consequently $P\le h_\beta$ on the whole half-line: before $c_\beta$ this follows from the common tangent and convexity of $h_\beta$, and afterwards from the maximum of $P$. Strict convexity also implies $s>c_\beta$. Equality occurs only at $r$ and $s$.

As $r$ increases, $s$ decreases strictly. Indeed
\[
 J(r,s)=\frac{2s-r}{3}-\frac{2rs}{3(r+s)},\qquad
 J_s>0,\quad 1+J_r>0,
\]
and differentiating $m_\tau-h_\beta(r)=h_\beta'(r)J(r,s)$ gives $s'(r)<0$. Moreover $s\to\infty$ as $r\downarrow0$ and $s\to c_\beta$ as $r\uparrow c_\beta$. Restrict $r$ to the interval where $r<1<s$. On this interval
\[
 Q(r)= (1-p)r+ps=\frac{1+rs(r+s)}{r^2+rs+s^2}
\]
is strictly increasing from zero to one. To see monotonicity, $Q(r)$ is the value at one of the chord of the strictly concave function $u^{1/3}$ between $r^3$ and $s^3$; increasing the left endpoint or decreasing the right endpoint strictly increases that value. At the left endpoint of the interval, $r\to0$ and $s\to\infty$; at the other endpoint either $r\to1$ or $s\to1$ (or both). This proves existence and uniqueness in \eqref{rseq} for every $q\in(0,1)$.

For these $r,s$, the two-point measure has first moment $q$ and third moment one. For any feasible $\mu$,
\[
 \int h_\beta\dd\mu\ge\int P\dd\mu\ge Aq-B+D
    =(1-p)h_\beta(r)+p m_\tau.
\]
Since $A,B>0$ and the contact set is exactly $\{r,s\}$, equality forces the stated measure. At $q=1$ Jensen's inequality forces $\mu=\delta_1$; the case $q=0$ is immediate.
\end{proof}

\begin{prop}[The selector relaxation]\label{exactrelax}
Let $\mathfrak C_\tau$ be the maximum of $Lq^{3/4}$ subject to
\begin{equation}\label{exactconstraints}
 0\le L\le1/\gamma,\quad 0\le q\le1,\qquad
 L[\gamma+\Phi_{\alpha L}(q)]\le K(\alpha)
       \quad(1/4\le\alpha\le29/100).
\end{equation}
If $L_{\C}=\sup_{N,M}C_{\C}(N,M)$ denotes the optimal dimension-independent constant, then $L_{\C}\le\mathfrak C_\tau$. Moreover the constraints in \eqref{exactconstraints} are equivalent, for each $L,q$, to the existence of a \emph{single} probability measure $\mu$ satisfying the two moments in \eqref{phimom} and
\[
 L\left[\gamma+\int h_{\alpha L}\dd\mu\right]\le K(\alpha)
 \qquad(1/4\le\alpha\le29/100).
\]
\end{prop}
\begin{proof}
Normalize a nonzero matrix by $\|T_A\|=1$, retain the notation of Proposition~\ref{varlittlewood}, and transpose if necessary so that $R\ge C$. With $q=(Z/L)^{4/3}$ and $v_i=x_i^{2/3}$, the inequalities for the arrays $P,Q,U$ give
\begin{equation}\label{twomoments}
 \sum_iw_iv_i\ge q,\qquad \sum_iw_iv_i^3\le1.
\end{equation}
Indeed, sum the estimates of the row sums of $(P_{ij}Q_{ij}U_{ij})^{1/3}$ and of $w_ix_i^2\le\sum_jQ_{ij}$. Let $\mu=\sum_iw_i\delta_{v_i}$. Lemma~\ref{selector} and Theorem~\ref{truncthm}, applied with the normalized levels $\min\{\alpha C^2v_i^3/R,\tau\}$, imply
\[
 K(\alpha)\ge R\left[\gamma+\int h_{\alpha L^4/R^3}\dd\mu\right].
\]
The function $\Psi(t)/t^3$ decreases for $t>0$, as follows from the decrease of $(1-e^{-u})/u$. Therefore $h_{k\beta}\ge k^3h_\beta$ for $0<k\le1$. The last right side is at least
\[
 \gamma R+L(L/R)^8\int h_{\alpha L}\dd\mu.
\]
It increases as a function of $R\ge L$, since its derivative is at least $\gamma-8m_\tau>0$. Evaluating at $R=L$ gives the joint constraints, hence \eqref{exactconstraints}. Parameters $\alpha\ge29/100$ impose no additional restrictions, since $K$ is increasing there and $K(29/100)>1+m_\tau/\gamma$. The same argument with $\alpha=1/4$ implies the selector constraints below $1/4$, where the bound in Lemma~\ref{selector} can be taken to be one.

For completeness, the maximum in \eqref{exactconstraints} exists. The value $\Phi_\beta(q)$ is continuous: for $0<q<1,\beta>0$ this follows from \eqref{rseq} and monotonicity; at $q=0,1$ it follows from the limits of the minimizing measures established in the proof. Uniformly in $q$, $|\Phi_\beta(q)-\Phi_{\beta'}(q)|\le|\beta-\beta'|$ by $|h_\beta(v)-h_{\beta'}(v)|\le|\beta-\beta'|v^3$. The feasible set is thus compact.

To prove the converse statement about a single measure, we may assume $L>0$ and $0<q<1$. For a feasible probability measure in \eqref{phimom} put
\[
 E_\mu(\alpha)=K(\alpha)-L\left[\gamma+\int h_{\alpha L}\dd\mu\right],
 \qquad
 E(\alpha)=K(\alpha)-L[\gamma+\Phi_{\alpha L}(q)].
\]
Each $E_\mu$ is strongly convex on $[1/4,29/100]$. In fact, before the clipping point the second derivative in $\alpha$ of $h_{\alpha L}(v)$ is at most $(\tau/\alpha)^2(2\tau)\le0.864$, and at the clipping point its first derivative jumps down. Since $K''(\alpha)=1/(4\alpha^3)>10$ and $L\le1/\gamma<1.13$, the convexity bound $E_\mu''\ge9$ holds in the sense of convexity after subtracting $9\alpha^2/2$. Integration preserves this bound. The same is true of $E=\sup_\mu E_\mu$.

On the open moment range the minimizing measure of Proposition~\ref{exactmom} depends smoothly on $(\beta,q)$. This follows by implicit differentiation in \eqref{rseq}: $J_s>0$, $s_r<0$, and the derivative in $r$ of the chord value $Q$ is positive, by strict concavity and the strict inequalities $r^3<1<s^3$. More explicitly, as a function of either endpoint, the derivative of the chord value has the sign of the difference between the corresponding derivative of $u^{1/3}$ and the chord slope. Differentiating the value at its contact measure gives
\begin{equation}\label{envelope}
 \partial_q\Phi_\beta(q)=A,\qquad
 \partial_\beta\Phi_\beta(q)=(1-p)r^3\Psi'(\beta r^3).
\end{equation}
Indeed the contributions from differentiating the two atoms and their weights equal those for the fixed tangent polynomial $P$ at the contact points; the first and third moments give precisely $A\dd q$. The remaining derivative is the explicit derivative of $h_\beta$ at the lower atom.

Let $\alpha_*$ minimize $E$ on the compact parameter interval and let $\mu_*$ be its contact measure. By \eqref{envelope}, $E_{\mu_*}$ has the same value and derivative as $E$ at $\alpha_*$. By convexity $\alpha_*$ also minimizes $E_{\mu_*}$ on the interval, including a possible endpoint. If \eqref{exactconstraints} holds, then $E_{\mu_*}(\alpha_*)=E(\alpha_*)\ge0$, so the same measure satisfies every selector constraint. At $q=0,1$, the contact measure is independent of $\alpha$, and at $L=0$ the assertion is immediate.
\end{proof}

\begin{prop}\label{momentbracket}
The constant in Proposition~\ref{exactrelax} satisfies
\[
 1.119093<\mathfrak C_{3/10}<1.119096.
\]
\end{prop}
\begin{proof}
For the upper bound put $z=1.119096$, $a=0.2553$, $\beta_0=az$, $r=0.99335$, $b=0.2086$, and
\[
 \psi(t)=t^3/3-t^5/10+t^7/42-t^9/216.
\]
The alternating exponential series gives $\psi\le\Psi$ on $[0,\tau]$; $\psi$ is increasing and convex there. Set
\[
 h=\psi(\beta_0r^3),\qquad d=3\beta_0r^2\psi'(\beta_0r^3),\qquad
 H(v)=h+d(v-r)-b(v^3-3r^2v+2r^3).
\]
Writing $H(v)=A_0v-bv^3+D_0$, we claim $H\le h_{\beta_0}$. Up to the clipping point this follows from the tangent to $\psi(\beta_0v^3)$; beyond it we need only $H\le\psi(\tau)$. For $v\le r$, $H(v)\le h$. For $v=r+w$, $w\ge0$, write $G(w)=h+dw-bw^2(3r+w)$. Since $G''\le-6br$, with $w_0=1/20$,
\[
 G(w)\le G(w_0)+\frac{G'(w_0)^2}{12br}.
\]
The following short rational comparisons suffice:
\begin{align*}
 0.00715165<h<0.00715166,&\qquad 0.06379338<d<0.06379339,\\
 G(w_0)<0.00876116,&\qquad |G'(w_0)|<0.000066.
\end{align*}
The first line follows by substitution in $\psi,\psi'$ (use $0.2800432096<\beta_0r^3<0.2800432097$); the second follows from $G(w_0)=h+dw_0-bw_0^2(3r+w_0)$ and $G'(w_0)=d-b(6rw_0+3w_0^2)$. Since $12br>2.4$, the bound for $G$ is less than $0.00876117<\psi(\tau)$. This proves the claim. The same first-line bounds give
\[
 H(1)>0.00754832,\qquad D_0=h-dr-2br^3>-0.46515.
\]

Suppose a feasible pair in \eqref{exactconstraints} has $Z=Lq^{3/4}\ge z$. Apply the minorant after scaling $v$ by $(L/z)^{1/3}$, since $h_{aL}(v)=h_{\beta_0}((L/z)^{1/3}v)$. Because $A_0>0,b>0$, the two moment constraints give
\[
 K(a)\ge(\gamma+D_0)L-bL^2/z+A_0 Z^{4/3}/z^{1/3}.
\]
For $L\in[z,1/\gamma]$ the first two terms increase: their derivative is at least $\gamma+D_0-2b/(\gamma z)>0$, using $\gamma>0.8862269$ and $2b/(0.8862269z)<0.421$. Therefore evaluating at $L=Z=z$ yields $K(a)\ge z[\gamma+H(1)]$. But
\[
 K(a)<1.00022006<1.00022027
       <z(0.8862269+0.00754832).
\]
The lower bound for $\gamma$ follows by squaring from $\pi>3.1415926$, obtained by Machin's identity and the alternating arctangent series. This proves the strict upper bound by compactness.

For the lower bound for the relaxation, take
\[
 L=1.119314,\quad r=0.994,\quad s=1.045,\quad
 p=\frac{1-r^3}{s^3-r^3},\quad q=(1-p)r+ps.
\]
Use the same probability measure $(1-p)\delta_r+p\delta_s$ for every selector parameter. Its third moment is one, and $q>0.9997369076$ gives $L^4q^3>(1.119093)^4$. To check feasibility, let
\[
 U(t)=t^3/3-t^5/10+t^7/42,\qquad \gamma_+=0.886227.
\]
Thus $\Psi\le U$ on $[0,\tau]$ and $\gamma<\gamma_+$ (use $\pi<355/113$). For $1/4\le\alpha\le0.267$ put
\[
 F(\alpha)=K(\alpha)-L[\gamma_++(1-p)U(\alpha Lr^3)+pU(\tau)].
\]
The expression $F$ is a lower bound for the selector slack of the fixed measure because $\alpha Lr^3<\tau$. Its second derivative exceeds $12$: use $U''(t)\le2t\le0.6$ and $1/(4(0.267)^3)-0.6(1.12)^3>12$. At $a=0.2553$, substitution in these rational expressions gives
\[
 F(a)>0.00000057,\qquad |F'(a)|<0.000537.
\]
Consequently on the whole interval $F\ge F(a)-F'(a)^2/24>0$. For $\alpha\ge0.267$, monotonicity of $K$ and the bound by the clipped value suffice:
\[
 K(0.267)-L[\gamma_++U(\tau)]>0.00039.
\]
This verifies the joint constraints for the fixed two-point measure and proves the lower bound.
\end{proof}

\begin{proof}[Proof of Theorem~\ref{uniformlittlewood}]
The assertion follows from Propositions~\ref{exactrelax} and \ref{momentbracket}.
\end{proof}
The preceding interval measures the loss in the two-moment approach, not a lower bound for the Littlewood constant. The exact relaxed value also admits a finite system of equations. At any maximizing pair in \eqref{exactconstraints}, $0<L<1/\gamma$ and $0<q<1$. In fact $L=1/\gamma$ forces $q=0$ by the constraint at $\alpha=1/4$, while $q=1$ and $L\ge1.11909$ are excluded by the constraint at $\alpha=0.2565$:
\[
 1.11909[0.8862269+\psi(0.2565\cdot1.11909)]>K(0.2565),
\]
with $\psi$ as in the proof of Proposition~\ref{momentbracket}. The lower bound for $\mathfrak C_\tau$ excludes the remaining boundary cases. The unique minimizing selector parameter $\alpha_*$ from Proposition~\ref{exactrelax} is interior: by \eqref{envelope} the derivative of $E$ at $1/4$ is negative, and at $29/100$ it is positive (use $L^2r^3\Psi'(\alpha Lr^3)\le(1/\gamma)^2\tau^2$). The constraint at $\alpha_*$ is active. Since $\partial_q E=-LA<0$ and $E$ is smoothly and strongly convex in $\alpha$, the implicit function theorem gives a smooth boundary $q=q(L)$ locally at the maximum. Differentiating $Lq(L)^{3/4}$ there, and using \eqref{envelope}, yields
\begin{equation}\label{stationaritymom}
 \begin{split}
 K(\alpha_*)&=L[\gamma+\Phi_{\alpha_*L}(q)],\\
 K'(\alpha_*)&=L^2(1-p)r^3\Psi'(\alpha_*Lr^3),\\
 Lq A &=3\alpha_* .
 \end{split}
\end{equation}
For the last identity, the stationarity in $L$ gives
$K(\alpha_*)+\alpha_*K'(\alpha_*)=(4/3)Lq A$, and $K+\alpha K'=4\alpha$.
Conversely, each solution of \eqref{rseq} and \eqref{stationaritymom} in the stated interior ranges is feasible by convexity in the selector parameter; hence the largest $Lq^{3/4}$ among these solutions is $\mathfrak C_\tau$. No optimization over probability laws remains in this characterization.

Combining Theorem~\ref{uniformlittlewood} with Corollary~\ref{littlewoodfinite} gives, for all positive integers $N,M$,
\[
 C_{\C}(N,M)\le\min\left\{1.119096,
        \frac{2}{\sqrt\pi\sqrt{(1+d_N)(1+d_M)}}\right\}.
\]
In particular the strict improvement over $2/\sqrt\pi$ persists as both dimensions tend to infinity.

\appendix
\Needspace{7\baselineskip}
\section{Elementary comparisons}\label{cert}
The estimates used above reduce to the following elementary comparisons.

\subsection{The chord bounds}
The classical bounds $333/106<\pi<355/113$ follow, for instance, from Machin's identity and the alternating series for the arctangent. We treat the odd orders using the algebra of the chord lengths rather than separate enclosures of the trigonometric quantities. Put $x=2\cos(\pi/m)$ and $r_1=\sqrt{4-x^2}$, and let $q_i=r_i/r_1$. The lists $(q_i)$ are $(1,x)$ and $(1,x,x^2-1)$ for $m=5$ and $m=7$, respectively. Writing $z=e^{i\pi/m}$, the identity $1-z+z^2-\cdots+z^{m-1}=0$, divided by $z^{(m-1)/2}$, gives
\[
 x^2-x-1=0\quad(m=5),\qquad x^3-x^2-2x+1=0\quad(m=7).
\]
Let $S=\sum_i q_i$ and $v=4-x^2$. Then $f_m=2r_1 S/m$ and
$f_{2m}=f_m/2+1/[m\sin(\pi/(2m))]$, where
\[
 \sin(\pi/(2m))=
 \begin{cases}
 (x-1)/2,&m=5,\\
 (x^2-x-1)/2,&m=7.
 \end{cases}
\]
For $m=5$, $vS^2=4x+3$, so $25f_5^2=16x+12$. For $m=7$, the identity $vS^2=4x^2+4x-1$ also gives $49 f_7^2=16x^2+16x-4$.

From \eqref{wallisstrong},
\[
 c_j=\frac{\Gamma(j+1/2)}{(2j-1)\sqrt\pi\,\Gamma(j+1)}
 <\frac1{(2j-1)\sqrt{\pi j}},
\]
so $c_{10}<1/100$ and $c_{14}<1/160$. For $m=5$, $x>8/5$, so $1/x<2/3$. By \eqref{chordg} with $k=2$, $G_{10}(t)\ge 1+t^2/4$ for $0\le t\le2/3$, since
$2c_{10}(2/3)^6/[1-(2/3)^{10}]<1/64$.
For $m=7$, $9/5<x<11/6$ by the cubic identity, and every ratio $t=q_i/q_j$, $i<j$, satisfies
$t^2\le(45/56)^2<2/3$. By \eqref{chordg} with $k=3$,
\[
 G_{14}(t)\ge1+\frac{t^2}{4}+\frac{t^4}{64},
\]
since $2c_{14}(2/3)^4/[1-(2/3)^7]<1/256$.

Denote the two displayed polynomial minorants by $g_m(t)$. Substituting them in \eqref{chordlower} gives
\[
 J_2-\frac{17}{16}J_1\ge\sqrt v\,C+D,
\]
where, with $\sigma=\sin(\pi/(2m))$,
\[
 C=\left(\frac2m\left(1+\frac1{m\sigma}\right)-\frac{17}{16}\right)
       \frac{2S}{m}+\frac8{m^2}\sum_{i<j}q_j g_m(q_i/q_j),
 \qquad D=\frac{4vS^2}{m^3}.
\]
Reduction by the quadratic or cubic identity gives
\begin{align*}
 m=5:\quad C&=\frac{263x-281}{1000},& D&=\frac{16x+12}{125},\\
 m=7:\quad C&=\frac{591x^2-187x-828}{2744},&D&=\frac{16x^2+16x-4}{343}.
\end{align*}
For $m=5$, $8/5<x<13/8$, so
\[
 \sqrt v\,C+D>\frac{\sqrt{87}}8\frac{699}{5000}
                   +\frac{188}{625}>\frac{37}{80},
\]
using $\sqrt{87}>93/10$. For $m=7$, the function $\sqrt{4-x^2}C(x)+D(x)$ is increasing on $[9/5,11/6]$:
on this interval $0<C<3/10$, $C'>7/10$, $D'>1/5$ and $\sqrt{4-x^2}>7/9$, so its derivative is larger than
\[
 \tfrac79\tfrac7{10}+\tfrac15-\tfrac{11}6\tfrac9{7}\tfrac3{10}>0 .
\]
At $x=9/5$ the function has value
\[
 \frac{4689\sqrt{19}}{85750}+\frac{1916}{8575}>\frac6{13},
\]
using $\sqrt{19}>61/14$. This proves the chord comparison for $m=7$.

For the two even orders the radical formulas give, respectively,
\begin{align*}
 J_2-\tfrac{17}{16}J_1
 &=\tfrac{1+\sqrt2}{32}+\tfrac{\sqrt{10}}8
 >\tfrac{37}{80} &&(m=4),\\
 J_2-\tfrac{17}{16}J_1
 &=\tfrac5{72}-\tfrac{11\sqrt3}{144}
     +\tfrac{4\sqrt7+\sqrt{13}}{27}
 >\tfrac6{13} &&(m=6).
\end{align*}
For the first use $\sqrt2>7/5$, $\sqrt{10}>79/25$; for the second use $\sqrt3<26/15$, $\sqrt7>37/14$ and $\sqrt{13}>18/5$. Finally $J_2=4/9+20/(9\sqrt3)>69/40$ for $m=3$, using $\sqrt3<26/15$. This proves \eqref{chordcomparison}.

\subsection{Estimates for the angular mean}
Put $S=\sqrt8$, $v(r)=1-r^2/8$, $x=r^2/4$, $U=v^2$, $\delta=x^3/36$ and $e_0=x^4/576$. Averaging the Taylor bounds for the cosine gives
\begin{equation}\label{angularenvelope}
 0<U-\delta\le\varphi(r)\le U-\delta+e_0\le U
 \qquad(0\le r\le4/\sqrt3).
\end{equation}
Indeed, $x\le4/3$, and $U-\delta\ge1/9-(4/3)^3/36>0$. The coefficients follow from $\av{\cos^{2j}\theta}_\theta=\binom{2j}{j}/4^j$.

Integration by parts and the complete beta integral give, for integers $n\ge1$,
\begin{align*}
 H_n&:=\frac1S+\int_0^S(1-v^n)\frac{\dd r}{r^2}
 =\frac1{\sqrt8}\prod_{j=1}^n\frac{2j}{2j-1},\\
 D_n&:=\int_0^S\delta v^n\frac{\dd r}{r^2}
 =\frac{2H_n}{3(2n+1)(2n+3)(2n+5)}.
\end{align*}
With $b=v(R)$, the change of variable $u=v(r)$ also gives
\begin{align}
 \int_R^S v^n\frac{\dd r}{r^2}&\le\frac4{R^3}\frac{b^{n+1}}{n+1},\\
 \int_R^S\delta v^n\frac{\dd r}{r^2}
 &=\frac{\sqrt2}{36}\int_0^b u^n(1-u)^{3/2}\dd u.\notag
\end{align}
The last integrand lies between $u^n(1-3u/2)$ and $u^n$.

By convexity, $\varphi^p\ge U^p-pU^{p-1}\delta$ for $p\ge1$; for $p=2$ we retain the additional term $\delta^2$. We obtain
\begin{align*}
 L_4(R)&\le H_8+4D_6+\int_R^S v^8\frac{\dd r}{r^2},\\
 L_2(R)&\le H_4+2D_2+\int_R^S(v^4-2\delta v^2)\frac{\dd r}{r^2}
           -\frac{R^{11}}{11\cdot4^6\cdot36^2}.
\end{align*}
For $R=\sqrt3$, $b=5/8$. The beta products give
\[
 H_8=\frac{16384}{6435\sqrt2}<\frac95+\frac1{2000},
 \qquad 4D_6=\frac{4096}{2297295\sqrt2}<\frac1{750}
\]
using $\sqrt2>140/99$. The remaining tail is at most
$4(5/8)^9/(27\sqrt3)<1/720$, since $(5/8)^3<1/4$ and $\sqrt3>5/3$.
For $R=4/\sqrt3$, $b=1/3$. We have
\[
 H_4+2D_2=\frac{1040}{567\sqrt2}<\frac{572}{441},
\]
and the tail inequalities above give
\[
 \int_R^S v^4\frac{\dd r}{r^2}\le\frac{\sqrt3}{6480}<\frac1{3600},
 \qquad 2\int_R^S\delta v^2\frac{\dd r}{r^2}
 \ge\frac{5\sqrt2}{11664}>\frac3{5000}.
\]
Moreover $R^{11}/(11\cdot4^6\cdot36^2)=64/(216513\sqrt3)>1/6000$.
Therefore
\begin{equation}\label{angularL}
 L_4(\sqrt3)<\frac95+\frac1{300},\qquad
 L_2(4/\sqrt3)<\frac{572}{441}+\frac1{3600}-\frac3{5000}-\frac1{6000}<\frac{389}{300}.
\end{equation}

For the estimate in \eqref{D2uniform}, put $d=2/7$ and $g(u)=u^2(u^2-d)^2$. Recall
$M=(1-d)^2/2+\int_0^2[(1-d)^2-g(\varphi(r))]\dd r/r^2$.
On $[0,1]$,
\[
 g''(u)=30u^4-24du^2+2d^2\ge-14d^2/5,
 \qquad g'(u)=2u(u^2-d)(3u^2-d)\ge-2d^2/3.
\]
For the latter inequality use $(u^2-d)(3u^2-d)\ge-d^2/3$ and $u\le1$.
Writing $\varphi-U=-\delta+e$, $0\le e\le e_0$, Taylor's formula gives
\[
 g(\varphi)\ge g(U)-g'(U)\delta-\tfrac23d^2e_0-\tfrac75d^2\delta^2 .
\]
On $[2,S]$, $v^4\le1/16<d$, so $g(U)\le d^2v^4$ there. The tail integral of $v^4/r^2$ is at most $1/320$. Hence
\begin{align*}
 M\le{}&H_{12}-2dH_8+d^2H_4+\frac{d^2}{320}
    +6D_{10}+2d^2D_2-8d\int_0^2\delta v^6\frac{\dd r}{r^2}\\
 &+\frac{2d^2}{3\cdot8064}+\frac{7d^2}{5\cdot22\cdot36^2}.
\end{align*}
Here the last two terms are the integrals of the Taylor errors. The beta formulas and $140/99<\sqrt2<99/70$ give
\[
 D_{10}=\frac{262144}{1673196525\sqrt2}<\frac1{9000},
 \qquad D_2=\frac8{2835\sqrt2}<\frac1{500}.
\]
By the tail bound for $D_6$,
\[
 \int_0^2\delta v^6\frac{\dd r}{r^2}
 \ge\frac1{\sqrt2}\left(\frac{1024}{2297295}-\frac1{18\cdot128\cdot7}\right)>\frac1{3700}.
\]
The main term satisfies
\[
 H_{12}-2dH_8+d^2H_4
 =\frac1{\sqrt2}\left[\frac{16384}{6435}\left(\frac{63360}{52003}-\frac47\right)+\frac{256}{1715}\right]
 <\frac{108}{85},
\]
using $63360/52003<145/119$ and $\sqrt2>140/99$. The two Taylor errors sum to less than $1/80000$, and
\[
 \frac{d^2}{320}+\frac{2d^2}{500}-\frac{8d}{3700}+\frac1{80000}<0.
\]
Consequently $M<108/85+1/1500$, so $M+\eta_3<9/7$ and $M+\eta_4<89/70$.

With $A,B,\ell$ as in Section~\ref{shortscalar}, set $E=A+10B/7$ and $C=E/16+25B/49-1/2$.
The bounds $152/375<\ell<5/12$ follow from the logarithmic series and the trapezoid bound for the integral of $1/t$ on $[1,3/2]$. The affine function $C$ is positive throughout this interval: its values at the endpoints are $109343/1568000$ and $2383/200704$. For the pairs $(f,q)=(35/29,37/80)$ and $(31/25,6/13)$, the affine function $Cf+Eq-B(89/70)$ is increasing in $\ell$: its derivative is
\[
 (297/64-90/7)(f/16+q)-(225/49)f+9(89/70)
 >-\tfrac{25}{3}(\tfrac9{112}+\tfrac12)-\tfrac{14}{3}\tfrac97+\tfrac{45}4>0.
\]
At $\ell=152/375$, direct substitution gives, respectively,
$41/203000$ and $220589/509600000$. Thus in both cases
\begin{equation}\label{angularM}
 (A+\tfrac{10}{7}B)(\tfrac f{16}+q) + (\tfrac{25}{49}B-\tfrac12)f-B(M+\eta_4)>0.
\end{equation}
The strict lower bounds $f_4>35/29$ and $f_6>31/25$ follow from $\sqrt2>41/29$ and $\sqrt3>43/25$.

\subsection{Integrals for the Gaussian regime}\label{gaussintapp}
Recall $Q(y)=1-y+y^2/4-y^3/36$, $p(y)=Q(y)+y^4/560$ and $R=4/\sqrt3$. Set $z(y)=Q(y)+y^4/576-y^5/14400$. The degree-ten Taylor lower bound for the cosine, averaged over the circle, gives $\varphi(r)\ge z(y)\ge Q(y)>0$ for $0\le y=r^2/4\le4/3$.

Put $v=1-3y/4$, and write
\[
 q(v)=\frac{11+156v+60v^2+16v^3}{243},\qquad
 b(v)=\frac{8072+2804v+416v^2+48v^3}{8505}.
\]
Thus $Q(y)=q(v)$ and $1-p(y)=(1-v)b(v)$. For $k\ge1$ let
\[
 \mathcal J_k(f)=\int_0^1 f(v)(1-v)^{k-3/2}\dd v.
\]
Integration by parts gives $\mathcal J_k(v^j)=j!/(k-1/2)_{j+1}$, where $(a)_j$ denotes the rising factorial. The change of variables yields
\[
 D_k=\tfrac{\sqrt3}{8}\mathcal J_k(q^2b^k)
 \ge\tfrac{\sqrt3}{8}\mathcal J_k(q^2)
 \left(\frac{\mathcal J_k(q^2b)}{\mathcal J_k(q^2)}\right)^k,
\]
by Jensen's inequality. In this estimate the degrees of the polynomials to be integrated are at most nine, independently of $k$. To obtain the bounds in \eqref{Dkvalues}, use $\sqrt3>173205/10^5$ and the moment formula above. More explicitly, set
\[
 (a_j)_{j=0}^6=(121,3432,25656,19072,8592,1920,256),
 \qquad (b_i)_{i=0}^3=(8072,2804,416,48).
\]
The two moments are
\begin{align*}
 Z_k&=\frac1{243^2}\sum_{j=0}^6\frac{a_j j!}{(k-1/2)_{j+1}},\\
 B_k&=\frac1{243^2\cdot8505}\sum_{j=0}^6\sum_{i=0}^3
 \frac{a_jb_i(j+i)!}{(k-1/2)_{j+i+1}}.
\end{align*}
Substituting $k=1,\ldots,6$ gives
\[
 \frac{173205}{8\cdot10^5}Z_k(B_k/Z_k)^k>
 \frac{d_k}{10^6},\qquad
 (d_k)_{k=1}^6=(272650,40080,13540,6180,3320,1980).
\]
For the remaining two integrals put
\[
 \widetilde b(v)=\frac{51916+17936v+2796v^2+236v^3+16v^4}{54675}.
\]
Then $1-z(y)=(1-v)\widetilde b(v)$. Writing $p$ and $z$ in terms of $v$, the same substitution gives
\begin{align*}
 C(2)&\ge\tfrac{\sqrt3}{4}\left[1+\tfrac12\mathcal J_1(b(1+p))\right],\\
 L_2(R)&\le\tfrac{\sqrt3}{4}\left[1+\tfrac12\mathcal J_1(\widetilde b(1+z))\right].
\end{align*}
The moment formula gives $1+\mathcal J_1(b(1+p))/2>299361/10^5$ and
$1+\mathcal J_1(\widetilde b(1+z))/2<29937/10^4$. Finally,
$173205/10^5<\sqrt3<1732051/10^6$ gives the first inequality in \eqref{Dkvalues} and
\begin{equation}\label{refinedL2}
 L_2(4/\sqrt3)<129633/10^5.
\end{equation}
\subsection{Reciprocity of the angular bounds}
For the reciprocity identity in Section~\ref{radial3}, put $W_j=r^j+r^{-j}$ and use $W_0=2$, $W_1=v+2$, and $W_{j+1}=(v+2)W_j-W_{j-1}$; the same identity applies to the octagon.

\section*{Acknowledgments}
The second author acknowledges partial support from CNPq/MCTI through grants \mbox{406457/2023-9} and \mbox{403964/2024-5}.

\medskip
\noindent\textbf{AI assistance.} ChatGPT was used for mathematical exploration and development of the new truncated inequality and the dimension-independent Littlewood estimate, for bibliographic search, and for developing and checking algebraic estimates in the revisions.

\Needspace{24\baselineskip}

\end{document}